\documentclass[11pt,reqno]{amsart}
\usepackage[margin=1in]{geometry}
\usepackage{tikz-cd}
\usepackage{amsmath,amssymb,amsthm,mathtools,stmaryrd,enumitem,needspace,xcolor,microtype,physics,xurl}
\definecolor{citationgreen}{HTML}{07eb57}
\usepackage[colorlinks=false, linkbordercolor=red, citebordercolor=citationgreen, urlbordercolor=cyan,pdfborder={0 0 1}]{hyperref}
\usepackage[nameinlink,capitalise]{cleveref}
\crefformat{equation}{#2(#1)#3}
\Crefformat{equation}{#2(#1)#3}
\numberwithin{equation}{section}

\newtheorem{theorem}{Theorem}[section]
\newtheorem{proposition}[theorem]{Proposition}
\newtheorem{lemma}[theorem]{Lemma}
\newtheorem{corollary}[theorem]{Corollary}
\theoremstyle{definition}
\newtheorem{definition}[theorem]{Definition}

\theoremstyle{remark}
\newtheorem{remark}[theorem]{Remark}

\newcommand{\Z}{\mathbb Z}
\newcommand{\R}{\mathbb R}
\newcommand{\T}{\mathbb T}

\newcommand{\Sph}{\mathrm{Sph}}
\newcommand{\dist}{\operatorname{dist}}
\newcommand{\width}{\operatorname{width}}
\newcommand{\Int}{\operatorname{Int}}
\newcommand{\HH}{\mathcal H}
\newcommand{\supp}{\operatorname{supp}}
\newcommand{\reg}{\mathrm{reg}}
\newcommand{\cS}{\mathcal S}

\newcommand{\Div}{\operatorname{div}}
\makeatletter
\renewcommand{\subsection}{%
  \@startsection{subsection}{2}{\z@}%
  {.5\linespacing\@plus.7\linespacing}%
  {.3\linespacing}%
  {\normalfont\bfseries}}
\makeatother

\title[The Sharp SYS Cube Inequality]{The Sharp SYS Cube Inequality in All Dimensions}
\author{Ruotong Jia}
\address{Key Laboratory of Pure and Applied Mathematics, School of Mathematical Sciences, Peking University, Beijing, 100871, P. R. China}
\email{2601110010@stu.pku.edu.cn}
\begin{document}

\begin{abstract}
We prove the sharp cube inequality for Schoen--Yau--Schick (SYS) manifolds in all dimensions without a spin assumption. The proof rests on a spherical-fibre theorem for maps of pairs from compact oriented Riemannian $n$-manifolds to $(n-2)$-cubes. If the scalar curvature exceeds the threshold determined by the distances between opposite faces, the two-dimensional fibre class is spherical in integral homology. We recover the sharp width bound for SYS bands and the obstruction to uniformly positive scalar curvature on SYS-enlargeable manifolds.
\end{abstract}

\maketitle

\tableofcontents

\section{Introduction}\label{sec:introduction}

A central theme in scalar curvature geometry, initiated by Gromov \cite{Gro18,Gro23}, is to turn qualitative topological obstructions to positive scalar curvature into sharp quantitative metric inequalities. One of the fundamental manifestations of this principle is Gromov's cube inequality, which bounds the positive scalar curvature of a Riemannian $n$-cube in terms of the distances between its pairs of opposite faces. Gromov established this inequality for $n\le 8$ using minimal hypersurfaces and $\mu$-bubbles \cite{Gro18}, and conjectured its validity in all dimensions. For spin manifolds, Wang--Xie--Yu \cite{WXY24} proved Gromov's cube inequality in all dimensions with the optimal constant by a Dirac operator method.

In the non-spin setting, extending the minimal hypersurface and $\mu$-bubble descent beyond dimension $7$ requires controlling both the singular sets of minimizing hypersurfaces and the topological invariants carried through the descent. Recently, Bi--Zhu \cite{BZ26} developed a singular dimension descent method for enlargeable manifolds based on weighted scalar curvature stability and conformal blow-up, and Bi \cite{Bi26} adapted this weighted $\mu$-bubble framework to establish the cube inequality in all dimensions.

The Schoen--Yau--Schick (SYS) condition \cite{SY79,Sch98} identifies a broad homological obstruction to positive scalar curvature that does not require a spin structure. In \cite{Jia26}, we proved that closed SYS manifolds admit no metric of positive scalar curvature in all dimensions, and obtained the sharp width bound for SYS bands as well as the resulting obstruction for SYS-enlargeable manifolds by carrying out singular dimension descent directly on noncompact proper carriers via conformal blow-up \cite{BZ26}.

In this paper we prove the SYS cube inequality for every $n\ge4$ and $1\le k\le n-3$. The coefficient $4\pi^2\frac{n-1}{n}$ is optimal for each fixed SYS target and each admissible $k$. We reduce the inequality to a statement about integral fibre classes by passing to a compact domain in the pullback of a torus covering.

The strategy of moving singularities into the pole regions while keeping the ambient metric fixed was developed in \cite[Appendices~C--D]{Ope26} and adapted to cubes by Bi \cite[Section~4]{Bi26}. Inspired by the construction of Brendle and Wang \cite[Section~3.7, (29)]{BW26}, in \cref{prop:singular-absorption} we combine finitely many regularized distance kernels into a single potential to control all coordinate corrections simultaneously. We state our main results below and introduce the notation in \cref{sec:preliminaries}.

\begin{theorem}[SYS cube inequality]\label{thm:sys-cube}
Let $n\ge4$, $1\le k\le n-3$ and let $(V^n,g)$ be a compact connected oriented Riemannian manifold with smooth boundary. Let $M^{n-k}$ be a closed SYS manifold and $F=(f,T):(V,\partial V)\to(M\times I^k,M\times\partial I^k)$ be a degree-one map with $f$ smooth and $T$ continuous surjective. Then
\begin{equation}\label{eq:sys-cube}
\inf_V R_g\le 4\pi^2\frac{n-1}{n}\sum_{i=1}^k\frac{1}{d_i^2}.
\end{equation}

Moreover, this constant is optimal.
\end{theorem}
The case $k=1$, together with the surface case in \cref{rem:degree-variants}, recovers the sharp SYS band inequality and the obstruction for SYS-enlargeable manifolds \cite[Appendix~A]{Jia26}. The same argument with no interval factors recovers the closed SYS obstruction \cite[Theorem~1.1]{Jia26}.

The geometric core of \cref{thm:sys-cube} is the following spherical-fibre theorem.
\begin{theorem}[Spherical fibres]\label{thm:spherical-fibres}
Let $(V^n,g)$ be a compact connected oriented Riemannian manifold with smooth boundary, $n\ge3$, and let $T:(V,\partial V)\to(I^{n-2},\partial I^{n-2})$ be a continuous surjective map of pairs. If
\begin{equation}\label{eq:spherical-hyp}
\inf_V R_g>4\pi^2\frac{n-1}{n}\sum_{i=1}^{n-2}\frac{1}{d_i^2},
\end{equation}
then $z(T)\in\Sph_2(V)$.
\end{theorem}
\section{Preliminaries}\label{sec:preliminaries}

For a manifold $M$ with boundary, write $\Int M=M\setminus\partial M$. For a subset $A\subset M$, denote by $\Int_M A$ its interior relative to $M$.

For a topological space $X$, a function $f:X\to\R$ and a nonnegative Borel measure $\mu$ on $X$, write
$$
\begin{aligned}
\supp_X f&\coloneqq\overline{\{x\in X:f(x)\ne0\}}^{\,X},\\
\supp_X\mu&\coloneqq\{x\in X:\mu(U)>0\ \forall\text{ open neighborhoods }U\text{ of }x\text{ in }X\}.
\end{aligned}
$$

Write $I=[-1,1]$. For a compact oriented Riemannian manifold $(V^n,g)$ with smooth boundary, $n\ge3$, let $1\le k\le n-2$ and consider a continuous surjective map of pairs
$$
T=(t_1,\ldots,t_k):(V,\partial V)\longrightarrow(I^k,\partial I^k).
$$

Write $V_i^\pm=t_i^{-1}(\{\pm1\})$ and $d_i=\dist_g(V_i^-,V_i^+)$ for $1\le i\le k$, using infinite distance between distinct components. Given a smooth map $f:V\to M$ into a closed, connected and oriented manifold $M^{n-k}$, the relative degree of $F=(f,T):(V,\partial V)\to(M\times I^k,M\times\partial I^k)$ is defined by
$$
F_*[V,\partial V]_{\Z}=(\deg F)[M\times I^k,M\times\partial I^k]_{\Z}.
$$

Following \cite[Section~2]{Jia26}, for a Riemannian metric $g$, write $\HH_g^k$ for the $k$-dimensional Hausdorff measure induced by the Riemannian distance.

For a path-connected topological space $X$ and an integer $j\ge 1$, we denote by $\Sph_j(X)$ the image of the Hurewicz map $\pi_j(X)\to H_j(X;\Z)$.

A closed connected oriented manifold $M^d$ of dimension $d\ge3$ is called \emph{SYS} if there exist $\alpha_1,\ldots,\alpha_{d-2}\in H^1(M;\Z)$ such that
$$
[M]_{\Z}\frown(\alpha_1\smile\cdots\smile\alpha_{d-2})\notin\Sph_2(M).
$$

\begin{definition}[Two-dimensional fibre class]\label{def:fibre-class}
For each integer $j\ge 1$, let $\omega_j\in H^j(I^j,\partial I^j;\Z)$ be the orientation class of the cube, normalized by $\langle\omega_j,[I^j,\partial I^j]_{\Z}\rangle=1$. For $m\ge 3$ and a continuous map of pairs $T:(V^m,\partial V^m)\to(I^{m-2},\partial I^{m-2})$, define
$$
z(T)=[V,\partial V]_{\Z}\frown T^*\omega_{m-2}\in H_2(V;\Z).
$$

\end{definition}

The following lemma shows that $z(T)$ is preserved under a smooth codimension-one cut.

\begin{lemma}\label{lem:cube-cut}
Let $m\ge4$ and $T=(t_1,\ldots,t_{m-2}):(V,\partial V)\to(I^{m-2},\partial I^{m-2})$ be a continuous map of pairs, where $t_{m-2}$ is smooth with $0$ as a regular value on both $V$ and $\partial V$. With a suitable induced orientation on $\Sigma=t_{m-2}^{-1}(0)$ and $\iota:\Sigma\hookrightarrow V$ the inclusion, we have
\begin{equation}\label{eq:cube-cut}
\iota_*z\bigl((t_1,\ldots,t_{m-3})|_\Sigma\bigr)=z(T).
\end{equation}

\end{lemma}

\begin{proof}
Write $B=(-\frac{1}{4},\frac{1}{4})^{m-3}$, $B'=(-\frac{1}{4},\frac{1}{4})^{m-2}$, and choose a smooth map $T'=(t'_1,\ldots,t'_{m-3}):V\to\R^{m-3}$ such that
$$
\max_{1\le j\le m-3}\sup_V|t'_j-t_j|<\frac{1}{4}.
$$

Consider the straight-line homotopy
$$
T_s=(1-s)(t_1,\ldots,t_{m-3})+sT',\forall s\in[0,1],
$$
then $T_s(\partial\Sigma)\cap\overline{B}=\varnothing$ and $(T_s,t_{m-2})(\partial V)\cap\overline{B'}=\varnothing$. By Sard's theorem, we may choose a regular value $y\in B$ of $T'|_\Sigma$, so that $(y,0)$ is also a regular value of $(T',t_{m-2})$ on $V$ and the preimage $S=(T',t_{m-2})^{-1}\{(y,0)\}$ is a closed surface in $\Int V$.

Let $\omega_B\in H^{m-3}(\R^{m-3},\R^{m-3}\setminus B;\Z)$ and $\omega_{B'}\in H^{m-2}(\R^{m-2},\R^{m-2}\setminus B';\Z)$ be the local orientation classes corresponding by excision to $\omega_{m-3}$ and $\omega_{m-2}$. Homotopy invariance yields
$$
((t_1,\ldots,t_{m-3})|_\Sigma)^*\omega_B=(T'|_\Sigma)^*\omega_B \quad\text{and}\quad T^*\omega_{B'}=(T',t_{m-2})^*\omega_{B'}.
$$

Applying the integral Thom cap identity to $T'|_\Sigma$ on $\Sigma$ and to $(T',t_{m-2})$ on $V$, we obtain
$$
z\bigl((t_1,\ldots,t_{m-3})|_\Sigma\bigr)=[\Sigma,\partial\Sigma]_{\Z}\frown(T'|_\Sigma)^*\omega_B=(i_S)_*[S]_{\Z}\in H_2(\Sigma;\Z)
$$
and
$$
z(T)=[V,\partial V]_{\Z}\frown(T',t_{m-2})^*\omega_{B'}=[S]_{\Z}\in H_2(V;\Z),
$$
where $i_S:S\hookrightarrow\Sigma$ is the inclusion and $S$ carries a suitable induced normal orientation. Pushing the first identity forward by $\iota_*$ yields \cref{eq:cube-cut}.

\end{proof}

\begin{lemma}\label{lem:smooth-lipschitz}
Let $(X^m,g)$ be a smooth Riemannian manifold, possibly with boundary. Suppose $u:X\to\R$ is locally Lipschitz and $h:X\to[0,\infty)$ is continuous with $|du|_g\le h$ $\HH_g^m$-almost everywhere. For every continuous $\varepsilon:X\to(0,\infty)$ there exists $v\in C^\infty(X)$ such that
$$
|v-u|<\varepsilon,\qquad |dv|_g\le h+\varepsilon.
$$

\end{lemma}

\begin{proof}
For each $p\in X$, choose local coordinates $x=(x^1,\ldots,x^m)$ centred at $p$, with $x^m\ge0$ if $p\in\partial X$. Write
$$
g=\sum_{i,j=1}^m g_{ij}(x)\,dx^i\otimes dx^j,\qquad
g^{(p)}\coloneqq\sum_{i,j=1}^m g_{ij}(0)\,dx^i\otimes dx^j.
$$

Choose $0<\delta_p<1$ so that
$$
\sqrt{\frac{1+\delta_p}{1-\delta_p}}\,h(p)<h(p)+\frac12\varepsilon(p).
$$

By continuity, both estimates below hold on every sufficiently small relatively compact coordinate ball or half-ball centred at $p$. Choose a countable locally finite cover by such charts $U_\alpha$ with centres $p_\alpha$, and write $g_\alpha=g^{(p_\alpha)}$ and $\delta_\alpha=\delta_{p_\alpha}$. Then on $U_\alpha$,
$$
(1-\delta_\alpha)g_\alpha\le g\le(1+\delta_\alpha)g_\alpha,\qquad
\sqrt{\frac{1+\delta_\alpha}{1-\delta_\alpha}}\sup_{U_\alpha}h\le\inf_{U_\alpha}h+\frac12\inf_{U_\alpha}\varepsilon.
$$

Let $(\psi_\alpha)$ be a subordinate smooth partition of unity. On each convex coordinate domain, $|du|_{g_\alpha}\le\sqrt{1+\delta_\alpha}\sup\limits_{U_\alpha}h$ almost everywhere, so $u$ is Lipschitz with this bound in $g_\alpha$. Extend $u$ to $\R^m$ by the McShane formula and mollify at a sufficiently small scale to obtain $v_\alpha$ satisfying
$$
|dv_\alpha|_g\le h+\frac{\varepsilon}{2},\qquad
|v_\alpha-u|<\frac{2^{-\alpha}\inf\limits_{U_\alpha}\varepsilon}{2(1+\sup\limits_{U_\alpha}|d\psi_\alpha|_g)}.
$$

Then $v=\sum\limits_\alpha\psi_\alpha v_\alpha$ satisfies $|v-u|<\varepsilon$. Since $\sum\limits_\alpha d\psi_\alpha=0$,
$$
|dv|_g\le\sum_\alpha\psi_\alpha|dv_\alpha|_g+\sum_\alpha|v_\alpha-u|\,|d\psi_\alpha|_g
\le h+\frac{\varepsilon}{2}+\frac{\varepsilon}{2}\sum_{\alpha\ge1}2^{-\alpha}=h+\varepsilon.
$$

\end{proof}

\section{Weighted \texorpdfstring{$\mu$}{mu}-bubble descent}\label{sec:descent}
Following the notation in \cite{BZ26}, for each integer $2\le m\le n$, $\lambda\ne\frac{1}{m}$, any smooth metric $g_m$ and smooth weight $f_m$ on an $m$-manifold, define the weighted scalar curvature
$$
\cS_{f_m}^{m,\lambda}(g_m)=R_{g_m}+2\Delta_{g_m}f_m-\frac{1-(m-1)\lambda}{1-m\lambda}|df_m|_{g_m}^2.
$$  

\subsection{Cube descent data and initialization}\label{subsec:cube-datum}

\begin{definition}[The $m$-dimensional cube datum]\label{def:cube-datum}
Let $(V^n,g)$ and $T:(V,\partial V)\to(I^{n-2},\partial I^{n-2})$ be as in \cref{thm:spherical-fibres}. For $3\le m\le n$, write
$$
\mathcal{D}_m=(V_m,T_m;f_m,h_m,\eta_m,\sigma_m).
$$

The required conditions are:
\begin{enumerate}[label=\textup{(A\arabic*)}]
\item\label{item:cube-manifold} $V_m\subset V$ is a compact oriented smoothly embedded $m$-manifold with smooth boundary, equipped with the induced metric $g_m=g|_{V_m}$, and $f_m\in C^\infty(V_m)$.
\item\label{item:cube-core} $T_m=(t_1,\ldots,t_{m-2}):(V_m,\partial V_m)\to(I^{m-2},\partial I^{m-2})$ is a continuous map of pairs. Write $U_j^{(m)}\coloneqq t_j^{-1}((-1, 1))$ and $\partial_\pm U_j^{(m)}\coloneqq\overline{U_j^{(m)}}\cap t_j^{-1}(\{\pm 1\})$. The core
$$
K_m\coloneqq\bigcap_{j=1}^{m-2}\overline{U_j^{(m)}}
$$
is compactly contained in $\Int V_m$, with each $t_j$ locally Lipschitz on $K_m$.
\item\label{item:cube-potentials} The family $h_m=(\mu_1,\ldots,\mu_{m-2})$ consists of smooth functions $\mu_j\in C^\infty(U_j^{(m)})$ satisfying $\mu_j(x)\to\pm\infty$ as $x\to\partial_\pm U_j^{(m)}$, while $\eta_m=(s_1,\ldots,s_{m-2})$ consists of smooth positive functions on $V_m$.
\item\label{item:cube-riccati} On each $U_j^{(m)}$,
$$
2|d\mu_j|_{g_m}\le\frac{1}{1-\lambda}\mu_j^2+s_j.
$$

\item\label{item:cube-reserve} The constant $\sigma_m$ is positive and on $K_m$ we have
\begin{equation}\label{eq:cube-reserve}
\cS_{f_m}^{m,\lambda}(g_m)\ge \sigma_m+\sum_{j=1}^{m-2}s_j.
\end{equation}

\item\label{item:cube-inv} With $\iota_m:V_m\hookrightarrow V$ the inclusion, the two-dimensional fibre class is preserved:
\begin{equation}\label{eq:cube-invariant}
(\iota_m)_*z(T_m)=z(T).
\end{equation}

\end{enumerate}
\end{definition}

Under the hypotheses of \cref{thm:spherical-fibres}, choose $0<\lambda<\frac{1}{n}$, $0<\ell_j<d_j$ for each $1\le j\le n-2$, and $0<\delta<\min\limits_{1\le j\le n-2}\frac{d_j-\ell_j}{2}$ such that
$$
\sigma_n\coloneqq\inf_V R_g-\sum_{j=1}^{n-2}s_j>0,\qquad\text{where}\quad s_j\coloneqq\frac{4\pi^2(1-\lambda)(1+\delta)^2}{\ell_j^2}.
$$

For each $j$, let $r_j\in C^\infty(V)$ satisfy $|r_j-\dist_g(\cdot,V_j^-)|<\delta$ and $|dr_j|_g\le 1+\delta$. Such $r_j$ exist by \cref{lem:smooth-lipschitz}, since $\dist_g(\cdot,V_j^-)$ is $1$-Lipschitz. The initial $n$-dimensional cube datum is $\mathcal{D}_n=(V,T_n;0,h_n,\eta_n,\sigma_n)$, where $\eta_n=(s_1,\ldots,s_{n-2})$ and $T_n=(t_1,\ldots,t_{n-2})$ with
$$
t_j(x)=\begin{cases}
-1, & r_j(x)\le\dfrac{d_j-\ell_j}{2},\\[10pt]
\dfrac{2}{\ell_j}\Bigl(r_j(x)-\dfrac{d_j}{2}\Bigr), & \dfrac{d_j-\ell_j}{2}<r_j(x)<\dfrac{d_j+\ell_j}{2},\\[10pt]
1, & r_j(x)\ge\dfrac{d_j+\ell_j}{2}.
\end{cases}
$$

We have
$$U_j^{(n)}=\bigl\{x\in V:\frac{d_j-\ell_j}{2}<r_j(x)<\frac{d_j+\ell_j}{2}\bigr\},$$ 
and we define $h_n=(\mu_1,\ldots,\mu_{n-2})$ by
$$
\mu_j=\frac{2\pi(1-\lambda)(1+\delta)}{\ell_j}\tan\Bigl(\frac{\pi}{2}\,t_j\Bigr)\qquad\text{on }U_j^{(n)}.
$$

By the choice of $\delta$, the new $t_j$ equals $\pm1$ on a neighborhood of $V_j^\pm$. Thus $K_n\subset\Int V$ and the straight-line homotopy from $T$ to $T_n$ is a homotopy of pairs. In particular, $z(T_n)=z(T)$. Differentiating the tangent function and using $|dr_j|_g\le1+\delta$ yields \ref{item:cube-riccati}. The other conditions follow from the definitions.
\subsection{Face barriers and weighted \texorpdfstring{$\mu$}{mu}-bubbles}

Fix an $m$-dimensional cube datum $\mathcal{D}_m=(V_m,T_m;f_m,h_m,\eta_m,\sigma_m)$, $3\le m\le n$, and choose $0<\varepsilon<\sigma_m$. Write
$$
\tau\coloneqq\sigma_m-\varepsilon+\sum_{j=1}^{m-3}s_j,\qquad C_m\coloneqq\bigcap_{j=1}^{m-3}\overline{U_j^{(m)}}\supset K_m,
$$
and $\Div_{f_m}Z\coloneqq\Div_{g_m}Z-\langle df_m,Z\rangle_{g_m}$. For $m=3$ the empty sum is zero and $C_3=V_3$.

\begin{proposition}\label{prop:face-barriers}
There exist an open neighborhood $W$ of $K_m$ with $\overline{W}\subset\Int V_m$, disjoint compact domains $D_\pm\subset\Int_{V_m} t_{m-2}^{-1}(\{\pm1\})$ with smooth boundary faces with $C_m\setminus W\subset\Int_{V_m} D_+\sqcup\Int_{V_m} D_-$, smooth vector fields $Z_\pm$ near $D_\pm$ with $|Z_\pm|_{g_m}\le 1$ equal to the outward unit normals along $\partial D_\pm\cap\Int V_m$ and tangent to $\partial V_m$ along $D_\pm\cap\partial V_m$, a constant $L>1$, and $\mu\in C^\infty(V_m)$, such that:
\begin{enumerate}[label=\textup{(B\arabic*)}]
\item\label{item:bar-div} $\|\Div_{f_m}Z_\pm\|_{L^\infty(D_\pm)}<L-1$;
\item\label{item:bar-const} $\mu=\pm L$ near $D_\pm$;
\item\label{item:bar-open} On $W$,
\begin{equation}\label{eq:cube-open-reserve}
\cS_{f_m}^{m,\lambda}(g_m)+\frac{1}{1-\lambda}\mu^2-2|d\mu|_{g_m}-\tau>\frac{\varepsilon}{2}.
\end{equation}

\end{enumerate}
\end{proposition}

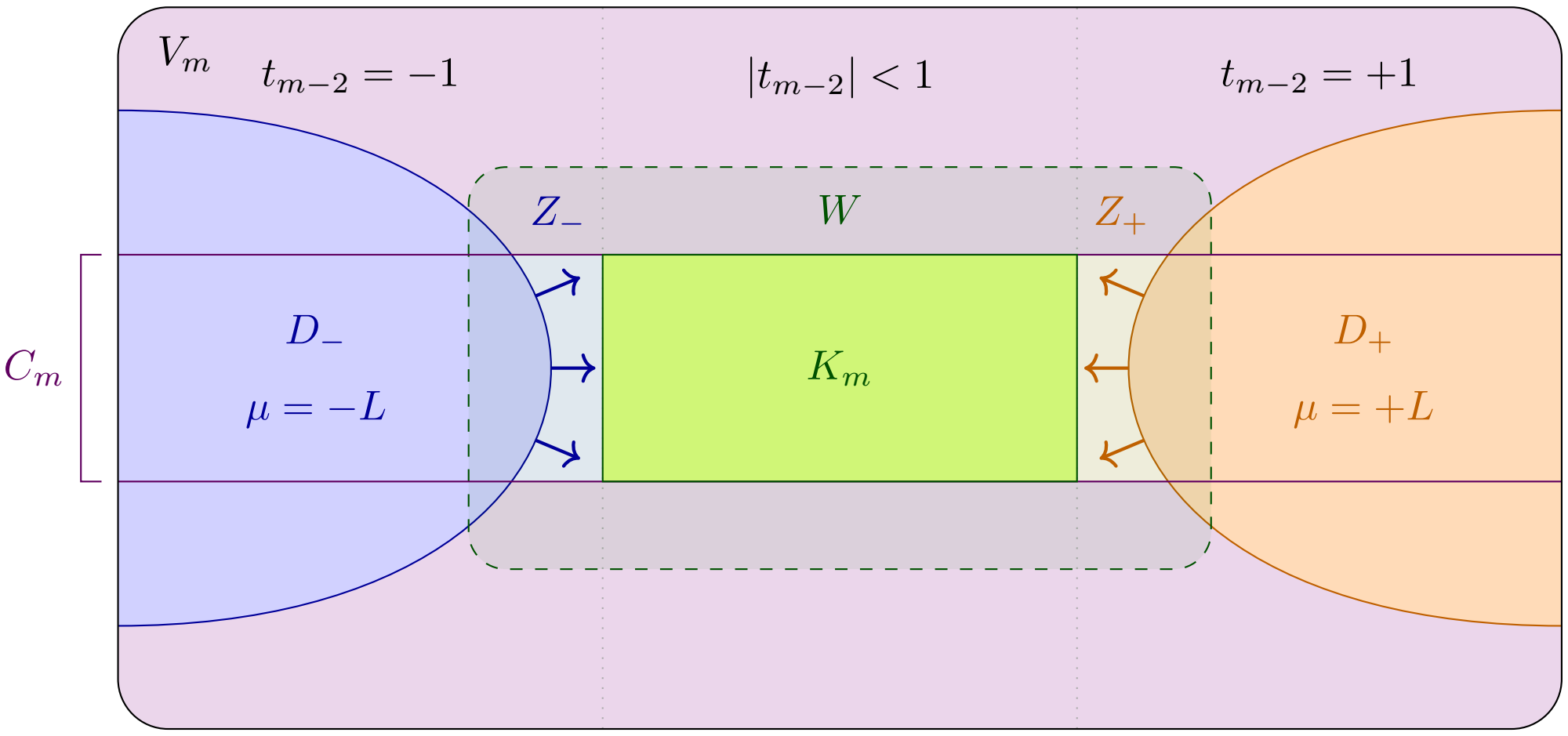
\begin{figure}[!htbp]
\centering
\begin{tikzpicture}[scale=.87,font=\small]
\colorlet{neg}{blue!60!black}
\colorlet{posface}{orange!75!black}
\colorlet{core}{green!32!black}
\colorlet{pole}{violet!75!black}
\begin{scope}
\clip[rounded corners=12pt] (0,0) rectangle (14,7);
\fill[blue!6] (0,0) rectangle (4.7,7);
\fill[orange!8] (9.3,0) rectangle (14,7);
\fill[violet!16] (0,0) rectangle (14,2.4) (0,4.6) rectangle (14,7);
\fill[lime!50!white] (4.7,2.4) rectangle (9.3,4.6);
\draw[gray!65,dotted] (4.7,0)--(4.7,7) (9.3,0)--(9.3,7);
\draw[neg,fill=blue!18] (0,1)..controls(5.6,1) and (5.6,6)..(0,6);
\draw[posface,fill=orange!28] (14,1)..controls(8.4,1) and (8.4,6)..(14,6);
\draw[core,dashed,rounded corners=9pt,fill=green!50!black,fill opacity=.07] (3.4,1.55) rectangle (10.6,5.45);
\draw[pole,thin] (0,2.4)--(14,2.4) (0,4.6)--(14,4.6);
\draw[core,thin] (4.7,2.4) rectangle (9.3,4.6);
\foreach \y/\dy in {2.8/-.18,3.5/0,4.2/.18}{
\pgfmathsetmacro{\xx}{4.2-0.305*(\y-3.5)^2}
\draw[neg,thick,->] (\xx,\y)--++(.43,\dy);
\draw[posface,thick,->] ({14-\xx},\y)--++(-.43,\dy);}
\end{scope}
\draw[rounded corners=12pt] (0,0) rectangle (14,7);
\draw[pole] (-.16,2.4)--(-.36,2.4)--(-.36,4.6)--(-.16,4.6);
\node[pole,left] at (-.36,3.5) {$C_m$};
\node at (.65,6.55) {$V_m$};
\node at (2.35,6.32) {$t_{m-2}=-1$};
\node at (7,6.32) {$|t_{m-2}|<1$};
\node at (11.65,6.32) {$t_{m-2}=+1$};
\node[neg] at (1.92,3.83) {$D_-$};
\node[neg] at (1.92,3.1) {$\mu=-L$};
\node[posface] at (12.08,3.83) {$D_+$};
\node[posface] at (12.08,3.1) {$\mu=+L$};
\node[core] at (7,5.04) {$W$};
\node[core] at (7,3.5) {$K_m$};
\node[neg] at (4.27,4.98) {$Z_-$};
\node[posface] at (9.73,4.98) {$Z_+$};
\end{tikzpicture}
\caption{The barrier regions $D_\pm$ and the potential $\mu$ in \cref{prop:face-barriers}.}
\label{fig:face-barriers}
\end{figure}

\begin{proof}
By \cref{eq:cube-reserve}, there is an open neighborhood $W$ of $K_m$ with $\overline{W}\subset\Int V_m$ on which 
 $$\cS_{f_m}^{m,\lambda}(g_m)-\tau-s_{m-2}>\frac{3\varepsilon}{4}.$$

Write $B_\pm\coloneqq(C_m\cap t_{m-2}^{-1}(\{\pm1\}))\setminus W$, which are disjoint compact sets. Then
$$C_m\setminus W= B_+\sqcup B_-, \qquad B_\pm\subset\Int_{V_m} t_{m-2}^{-1}(\{\pm1\}).$$

Choose $\chi_\pm^0\in C^\infty(V_m,[0,1])$ with $\chi_\pm^0=1$ near $B_\pm$ and $\supp_{V_m}\chi_\pm^0\subset\Int_{V_m} t_{m-2}^{-1}(\{\pm1\})$. Let $(y,r)\in\partial V_m\times[0,r_0)$ be inward normal collar coordinates, and choose $\beta\in C^\infty([0,\infty),[0,1])$ with $\beta=0$ on $[0,1]$ and $\beta=1$ on $[2,\infty)$. For $0<2\rho<r_0$, write
$$
\chi_\pm(y,r)=\bigl(1-\beta\bigl(\frac{r}{\rho}\bigr)\bigr)\chi_\pm^0(y,0)+\beta\bigl(\frac{r}{\rho}\bigr)\chi_\pm^0(y,r)
$$
in the collar and $\chi_\pm=\chi_\pm^0$ elsewhere. By compactness of $B_\pm$ and $\supp_{V_m}\chi_\pm^0$, for sufficiently small $\rho$ we have
$$
\chi_\pm=1\ \text{near }B_\pm,\quad
\supp_{V_m}\chi_\pm\subset\Int_{V_m} t_{m-2}^{-1}(\{\pm1\}),\quad
d\chi_\pm(\nu_{\partial V_m})=0\ \text{on }\partial V_m.
$$

Choose $c_\pm\in(0,1)$ to be a common regular value of $\chi_\pm$ and $\chi_\pm|_{\partial V_m}$ and define
$$
D_\pm\coloneq\chi_\pm^{-1}([c_\pm, 1])
$$
such that
$$
B_\pm\subset\Int_{V_m} D_\pm,
\qquad
D_\pm\subset\Int_{V_m} t_{m-2}^{-1}(\{\pm1\}).
$$

The level-set faces $\{\chi_\pm=c_\pm\}$ meet $\partial V_m$ orthogonally. Define $Z_\pm$ near these faces by multiplying
$$
-\frac{\nabla_{g_m}\chi_\pm}{|\nabla_{g_m}\chi_\pm|_{g_m}}
$$
by a smooth cutoff in $[0,1]$ equal to $1$ on the face and supported where $d\chi_\pm\ne0$, and extend by zero. Then $|Z_\pm|_{g_m}\le1$ and $\langle Z_\pm,\nu_{\partial V_m}\rangle_{g_m}=0$ on $D_\pm\cap\partial V_m$. Thus we obtain bounded weighted divergences on the compact sets $D_\pm$. We may therefore choose
$$
L>1+\max\left\{
\|\Div_{f_m}Z_+\|_{L^\infty(D_+)},
\|\Div_{f_m}Z_-\|_{L^\infty(D_-)}
\right\},
$$
which establishes \ref{item:bar-div}.

Define the truncation map
$$
T_L(s)\coloneq\max\{-L,\min\{s,L\}\}, \forall s\in\R,
$$
and
$u:V_m\to[-L,L]$ by
$$
u(x)\coloneq
\begin{cases}
T_L(\mu_{m-2}(x)),
& x\in U_{m-2}^{(m)},\\
-L,& t_{m-2}(x)=-1,\\
L,& t_{m-2}(x)=1.
\end{cases}
$$

Then $u$ is globally Lipschitz on $V_m$ and by \ref{item:cube-riccati}
$$
\frac{1}{1-\lambda}u^2-2|du|_{g_m}
\geq-s_{m-2}
\qquad
\mathcal H^m_{g_m}\text{-a.e. on }V_m.
$$

Choose open neighborhoods $N_\pm$ of $D_\pm$ with $\overline{N_\pm}\subset
\Int_{V_m} t_{m-2}^{-1}(\{\pm1\})$ and a smooth cutoff function $\vartheta:V_m\to[0,1]$ such that $\vartheta=0$ near $D_+\sqcup D_-$ and $\vartheta=1$ outside $N_+\sqcup N_-$. 

For $\rho>0$, apply \cref{lem:smooth-lipschitz} with $h=\frac12\bigl(\frac{u^2}{1-\lambda}+s_{m-2}\bigr)$ and tolerance $\rho$ to obtain a smooth $v$ with $|v-u|<\rho$ and $|dv|_{g_m}\le h+\rho$.

Then $\mu=(1-\vartheta)u+\vartheta v$ is smooth and equals $\pm L$ near $D_\pm$. Since $du=0$ wherever $\vartheta\ne1$, we have
$$
|\mu-u|\le\rho,\qquad |d\mu|_{g_m}\le h+\rho\left(1+\sup_{V_m}|d\vartheta|_{g_m}\right).
$$

Taking $\rho$ sufficiently small yields
$$
\frac{\mu^2}{1-\lambda}-2|d\mu|_{g_m}\ge\frac{u^2}{1-\lambda}-\frac{u^2}{1-\lambda}-s_{m-2}-\frac{\varepsilon}{4}=-s_{m-2}-\frac{\varepsilon}{4}.
$$

Together with the curvature bound on $W$, this implies \ref{item:bar-open}.
\end{proof}
\begin{proposition}\label{prop:weighted-minimizer}
Consider the weighted $\mu$-bubble functional
$$
\mathcal{F}(E)\coloneqq\int_{\partial^*E\cap\Int V_m}e^{-f_m}\,d\HH^{m-1}_{g_m}-\int_E \mu e^{-f_m}\,d\HH^m_{g_m}
$$
among all Caccioppoli sets $E\subset V_m$. There exists a minimizer $E$ such that, with
$$
\Sigma\coloneqq\overline{\supp_{\Int V_m}|D\mathbf{1}_E|}^{\,V_m},
$$
where $|D\mathbf{1}_E|$ is the relative perimeter measure on $\Int V_m$, the following hold.
\begin{enumerate}[label=\textup{(C\arabic*)}]
\item\label{item:min-barrier} $\mathbf{1}_E=1$ on $D_+$ and $\mathbf{1}_E=0$ on $D_-$, both $\HH^m_{g_m}$-a.e. Hence $\Sigma\cap(\Int_{V_m} D_+\sqcup\Int_{V_m} D_-)=\varnothing$ and $\Sigma\cap(C_m\setminus W)=\varnothing$;
\item\label{item:min-reg} $\Sigma\cap\Int V_m=\Sigma_{\reg}\sqcup S$, where $\Sigma_{\reg}$ is a smooth two-sided hypersurface of multiplicity one, $S$ is relatively closed in $\Int V_m$ with $\dim_{\HH}S\le m-8$ (empty for $m\le 7$), and along $\Sigma_{\reg}$ with outward unit normal $\nu$ and mean curvature $H_\Sigma$ the first variation reads $H_\Sigma-\nu(f_m)=\mu$;
\item\label{item:min-stab} For every $\varphi\in C_c^\infty(\Sigma_{\reg}\cap W)$,
\begin{equation}\label{eq:cube-stability}
\begin{aligned}
Q(\varphi)&\coloneqq\int_{\Sigma_{\reg}}\Bigl(2|d\varphi|_{g_\Sigma}^2+\Bigl(\cS_{f_m|_{\Sigma_{\reg}}}^{m-1,\frac{\lambda}{1-\lambda}}(g_\Sigma)-\tau\Bigr)\varphi^2\Bigr)e^{-f_m}\,d\HH^{m-1}_{g_\Sigma}\\
&\ge\frac{\varepsilon}{2}\int_{\Sigma_{\reg}}\varphi^2 e^{-f_m}\,d\HH^{m-1}_{g_\Sigma}.
\end{aligned}
\end{equation}

\end{enumerate}
\end{proposition}

\begin{proof}
Let $\{E_j\}$ be a minimizing sequence for $\mathcal{F}$. Then
$$
\begin{aligned}
e^{-\max\limits_{V_m}f_m}|D\mathbf{1}_{E_j}|(\Int V_m)
&\le\int_{\partial^*E_j\cap\Int V_m}e^{-f_m}\,d\HH^{m-1}_{g_m}\\
&=\mathcal{F}(E_j)+\int_{E_j}\mu e^{-f_m}\,d\HH^m_{g_m}\\
&\le\sup_k\mathcal{F}(E_k)+\int_{V_m}|\mu|e^{-f_m}\,d\HH^m_{g_m}<\infty.
\end{aligned}
$$

By BV compactness, after passing to a subsequence, $\mathbf{1}_{E_j}\to\mathbf{1}_E$ in $L^1(V_m,d\HH^m_{g_m})$ for a Caccioppoli set $E$. Lower semicontinuity of the weighted perimeter and continuity of the volume term imply
$$
\mathcal{F}(E)\le\varliminf_{j\to\infty}\mathcal{F}(E_j).
$$

Hence $E$ minimizes $\mathcal{F}$. Since the relative perimeter of $E$ vanishes off $\Sigma$, $\mathbf1_E$ is almost everywhere constant on each connected component of $V_m\setminus\Sigma$. Modifying $E$ on a null set, we assume throughout that $\mathbf1_E$ is locally constant on $V_m\setminus\Sigma$.

For any competing Caccioppoli set $F$, write $\widehat F\coloneqq(F\cup D_+)\setminus D_-$. Cancelling unchanged boundary portions and applying the Gauss--Green formula with $Z_\pm$ on $D_+\setminus F$ and $F\cap D_-$, with zero flux on $\partial V_m$ by tangency, yields
$$
\begin{aligned}
\mathcal{F}(\widehat F)-\mathcal{F}(F)&\le\int_{D_+\setminus F}\bigl(\Div_{f_m}Z_+-\mu\bigr)e^{-f_m}\,d\HH^m_{g_m}+\int_{F\cap D_-}\bigl(\Div_{f_m}Z_-+\mu\bigr)e^{-f_m}\,d\HH^m_{g_m}\\
&\le -\int_{D_+\setminus F}e^{-f_m}\,d\HH^m_{g_m}-\int_{F\cap D_-}e^{-f_m}\,d\HH^m_{g_m},
\end{aligned}
$$
where the last inequality follows from \cref{prop:face-barriers}~\ref{item:bar-div}--\ref{item:bar-const}. Taking $F=E$ and using minimality, we obtain
$$
0\le \mathcal{F}(\widehat E)-\mathcal{F}(E)
\le -\int_{D_+\setminus E}e^{-f_m}\,d\HH^m_{g_m}
-\int_{E\cap D_-}e^{-f_m}\,d\HH^m_{g_m}.
$$

Both integrals vanish, so $E$ contains $D_+$ and is disjoint from $D_-$ up to $\HH^m_{g_m}$-null sets. Its relative perimeter measure vanishes on $\Int_{V_m} D_+\sqcup\Int_{V_m} D_-$, which yields \ref{item:min-barrier}. Interior regularity for prescribed-mean-curvature minimizers \cite{Giu84,Eic09,CL24} and the first variation imply \ref{item:min-reg}.

For $\varphi\in C_c^\infty(\Sigma_{\reg}\cap W)$, the second variation of $\mathcal{F}$ along $\Sigma_{\reg}$ reads
$$
\int_{\Sigma_{\reg}}|d\varphi|_{g_\Sigma}^2 e^{-f_m}\,d\HH^{m-1}_{g_\Sigma}\ge\int_{\Sigma_{\reg}}\bigl(\operatorname{Ric}_{g_m}(\nu,\nu)+|A|^2+D^2_{g_m}f_m(\nu,\nu)+\nu(\mu)\bigr)\varphi^2 e^{-f_m}\,d\HH^{m-1}_{g_\Sigma}.
$$

We collect the identities and inequalities used below, starting with the Gauss equation.
$$
\begin{aligned}
2\operatorname{Ric}_{g_m}(\nu,\nu)&=R_{g_m}-R_{g_\Sigma}+H_\Sigma^2-|A|^2,\\
\Delta_{g_m}f_m&=\Delta_{g_\Sigma}f_m+D^2_{g_m}f_m(\nu,\nu)+H_\Sigma\nu(f_m),\\
|df_m|_{g_m}^2&=|df_m|_{g_\Sigma}^2+\nu(f_m)^2,\\
|A|^2&\ge\frac{1}{m-1}H_\Sigma^2,\\
H_\Sigma&=\mu+\nu(f_m),\\
2\nu(\mu)&\ge -2|d\mu|_{g_m}.
\end{aligned}
$$

Combining these estimates and completing the square, we obtain
$$
\begin{aligned}
&2\bigl(\operatorname{Ric}_{g_m}(\nu,\nu)+|A|^2+D^2_{g_m}f_m(\nu,\nu)+\nu(\mu)\bigr)\\
&\ge\cS_{f_m}^{m,\lambda}(g_m)-R_{g_\Sigma}-2\Delta_{g_\Sigma}f_m+\frac{1-(m-1)\lambda}{1-m\lambda}|df_m|_{g_\Sigma}^2-2|d\mu|_{g_m}\\
&\quad+\frac{1-(m-1)\lambda}{1-m\lambda}\nu(f_m)^2+\frac{m}{m-1}\bigl(\mu+\nu(f_m)\bigr)^2-2\bigl(\mu+\nu(f_m)\bigr)\nu(f_m).
\\
&=\cS_{f_m}^{m,\lambda}(g_m)-R_{g_\Sigma}-2\Delta_{g_\Sigma}f_m+\frac{1-(m-1)\lambda}{1-m\lambda}|df_m|_{g_\Sigma}^2-2|d\mu|_{g_m}\\
&\quad+\frac{\mu^2}{1-\lambda}+\frac{1-\lambda}{(m-1)(1-m\lambda)}
\left(\nu(f_m)+\frac{1-m\lambda}{1-\lambda}\mu\right)^2
\\
&\ge\cS_{f_m}^{m,\lambda}(g_m)-R_{g_\Sigma}-2\Delta_{g_\Sigma}f_m+\frac{1-(m-1)\lambda}{1-m\lambda}|df_m|_{g_\Sigma}^2-2|d\mu|_{g_m}+\frac{\mu^2}{1-\lambda}.
\end{aligned}
$$

Substituting this lower bound and \cref{eq:cube-open-reserve} into the second variation yields \cref{eq:cube-stability}.
\end{proof}

\subsection{Barriers near the singular set}\label{subsec:singular-barriers}

\begin{proposition}\label{prop:singular-absorption}
Assume $4\le m\le n$. There exist continuous functions $\widehat t_1,\ldots,\widehat t_{m-3}:V_m\to I$ agreeing with $t_j$ on $t_j^{-1}(\{\pm1\})$, smooth potentials $\widehat\mu_j\in C^\infty(\widehat U_j)$ on $\widehat U_j\coloneqq\widehat t_j^{-1}((-1,1))$ satisfying $\widehat\mu_j(x)\to\pm\infty$ as $x\to\partial_\pm\widehat U_j$, and smooth positive functions $\widehat s_1,\ldots,\widehat s_{m-3}\in C^\infty(V_m)$, such that:
\begin{enumerate}[label=\textup{(D\arabic*)}]
\item\label{item:sing-riccati} On each $\widehat U_j$, we have 
$$2|d\widehat\mu_j|_{g_m}\le\frac{1}{1-\lambda}\widehat\mu_j^2+\widehat s_j,$$ 
and each $\widehat t_j$ is locally Lipschitz on $V_m\setminus P$, where
$$
P\coloneqq\bigcup_{j=1}^{m-3}\Int_{V_m}\widehat t_j^{-1}(\{\pm1\});
$$
\item\label{item:sing-cover} $S\subset P$;
\item\label{item:sing-op} The operator
$$
\mathcal L\psi\coloneqq-2\Delta_{g_\Sigma}\psi+2\langle df_m,d\psi\rangle_{g_\Sigma}
+\left(\cS_{f_m|_{\Sigma_{\reg}}}^{m-1,\frac{\lambda}{1-\lambda}}(g_\Sigma)-\sigma_m+\varepsilon-\sum_{j=1}^{m-3}\widehat s_j\right)\psi
$$
satisfies
$$
\int_{\Sigma_{\reg}}\varphi\,\mathcal L\varphi\,e^{-f_m}\,d\HH^{m-1}_{g_\Sigma}\ge 0\qquad\text{for all }\varphi\in C_c^\infty(\Sigma_{\reg}\cap W).
$$

\end{enumerate}
\end{proposition}

Write $S_0\coloneqq S\cap C_m$. By \ref{item:min-barrier} and \ref{item:min-reg}, $S_0=S\cap C_m\cap\overline W$ is compact. Assume $S_0\ne\varnothing$, so $m\ge8$. Write $B_r(y)$ for the open geodesic ball in $(V_m,g_m)$,
$$
B_r(y)=\{x\in V_m:\dist_{g_m}(x,y)<r\}.
$$

Fix $r_0>0$ so small that $\overline{B}_{2r_0}(y)$ lies in a normal coordinate ball centred at $y$ and contained in $W$ for every $y\in S_0$. Define
$$
\eta(s)=\begin{cases}e^{-\frac1s},&s>0\\0,&s\le0\end{cases},\qquad \chi(t)=\int_0^t\frac{\eta(4r_0^2-s)}{\eta(4r_0^2-s)+\eta(s-r_0^2)}\,ds, \forall t\ge 0.
$$

Then $\chi$ is smooth and nondecreasing, with $\chi(t)=t$ for $0\le t\le r_0^2$ and $\chi(t)=\chi(4r_0^2)$ for $4r_0^2\le t\le+\infty$.

Let $\mathcal B$ be a finite family of such geodesic balls satisfying
\begin{itemize}
\item $y\in S_0$ for every $B_r(y)\in\mathcal B$,
\item $0<r<r_0$ for every $B_r(y)\in\mathcal B$,
\item $\displaystyle\sum\limits_{B_r(y)\in\mathcal B}r^{m-8+\frac12}\le1$.
\end{itemize}
For $x\in V_m$, define
\begin{equation}\label{eq:common-potential}
\Psi_{\mathcal B}(x)\coloneqq1+\sum_{B_r(y)\in\mathcal B}\frac{r^{m-8+\frac12}}{\bigl(\chi(\dist_{g_m}(x,y)^2)+r^2\bigr)^{\frac{m-4}{2}}},\qquad \omega_{\mathcal B}\coloneqq\log\Psi_{\mathcal B}.
\end{equation}

Note that the squared distance to $y$ is smooth near $\overline{B_{2r_0}(y)}$ and its truncation is constant outside this ball, we have $\Psi_{\mathcal B},\omega_{\mathcal B}\in C^\infty(V_m)$.

\begin{lemma}\label{lem:common-potential}
There exist $c,C>0$ independent of $\mathcal B$ such that for every $\varphi\in C_c^\infty(\Sigma_{\reg}\cap W)$,
\begin{equation}\label{eq:common-gradient}
\int_{\Sigma_{\reg}}\left(\frac14|d\omega_{\mathcal B}|_{g_m}^2+c\Psi_{\mathcal B}^{\frac{2}{m-4}}\right)\varphi^2e^{-f_m}\,d\HH^{m-1}_{g_\Sigma}
\le\int_{\Sigma_{\reg}}\left(|d\varphi|_{g_\Sigma}^2+C\varphi^2\right)e^{-f_m}\,d\HH^{m-1}_{g_\Sigma}.
\end{equation}

\end{lemma}

\begin{proof}
Fix $B_r(y)\in\mathcal B$. On $B_{r_0}(y)$, write $P_y(x)=\frac12\dist_{g_m}(x,y)^2$. In normal coordinates centred at $y$, $P_y(x)=\frac12|x|^2$ and $\Gamma^k_{ij}(x)=O(|x|)$. Hence
$$
(D^2_{g_m}P_y)_{ij}=\delta_{ij}-\sum_{k=1}^m\Gamma^k_{ij}(x)x^k=(g_m)_{ij}+O(|x|^2).
$$

On $\Sigma_{\reg}\cap B_{r_0}(y)$, we have $|dP_y|_{g_m}=|x|=\dist_{g_m}(x,y)$ and
$$
|dP_y|_{g_\Sigma}^2=2P_y-|\nu(P_y)|^2.
$$

Taking the tangential trace and using $H_\Sigma=\mu+\nu(f_m)$, we obtain
$$
\begin{aligned}
\Delta_{g_\Sigma}P_y-\langle df_m,dP_y\rangle_{g_\Sigma}
&=\operatorname{tr}_{T_x\Sigma}D^2_{g_m}P_y-\mu\,\nu(P_y)-\langle df_m,dP_y\rangle_{g_m}\\
&=m-1+O(|x|^2)+O(|x|)\\
&=m-1+O(\dist_{g_m}(x,y)),
\end{aligned}
$$
since $|\mu\,\nu(P_y)|+|\langle df_m,dP_y\rangle_{g_m}|\le (|\mu|+|df_m|_{g_m})|x|\le \max\limits_{\overline W}(|\mu|+|df_m|_{g_m})\,|x|$ on $\Sigma_{\reg}\cap W$ in these coordinates.
The kernel in \eqref{eq:common-potential} is
$$
H_{y,r}(x)\coloneqq\bigl(\chi(\dist_{g_m}(x,y)^2)+r^2\bigr)^{-\frac{m-4}{2}}
=(2P_y(x)+r^2)^{-\frac{m-4}{2}}\quad\text{on }B_{r_0}(y).
$$

By compactness of $S_0$, we may fix $\delta\in(0,r_0)$ independent of $y,r$ such that the error above is at most $\frac12$ in absolute value on $\Sigma_{\reg}\cap B_\delta(y)$. There the chain rule yields
$$
\begin{aligned}
&-\Delta_{g_\Sigma}H_{y,r}+\langle df_m,dH_{y,r}\rangle_{g_\Sigma}\\
&=\frac{(m-4)H_{y,r}}{2P_y+r^2}\left(\Delta_{g_\Sigma}P_y-\langle df_m,dP_y\rangle_{g_\Sigma}-(m-2)\frac{|dP_y|_{g_\Sigma}^2}{2P_y+r^2}\right)\\
&\ge\frac{(m-4)H_{y,r}}{2P_y+r^2}\left(m-1-\frac12-(m-2)\frac{2P_y-|\nu(P_y)|^2}{2P_y+r^2}\right)\\
&=\frac{(m-4)H_{y,r}}{2P_y+r^2}\left(\frac12+(m-2)\frac{r^2+|\nu(P_y)|^2}{2P_y+r^2}\right)\\
&\ge\frac{(m-4)H_{y,r}}{2(2P_y+r^2)}+\frac{(m-4)(m-2)H_{y,r}}{(2P_y+r^2)^2}|\nu(P_y)|^2\\
&\ge\frac{m-4}{2}H_{y,r}^{1+\frac{2}{m-4}}+\frac{|\nu(H_{y,r})|^2}{H_{y,r}}.
\end{aligned}
$$

By the choice of $\chi$ and compactness of $S_0$,
$$
\sup_{V_m\setminus B_\delta(y)}\left(H_{y,r}+H_{y,r}^{-1}+|dH_{y,r}|_{g_m}+|D^2_{g_m}H_{y,r}|_{g_m}\right)\le C_\delta
$$
with $C_\delta$ depending only on $\delta,r_0,\chi$ and the ambient geometry near $S_0$. Since $H_\Sigma=\mu+\nu(f_m)$, the tangential trace formula yields, for some $C_{\mathrm{ker}}>0$ depending only on $C_\delta,m$ and $\max\limits_{\overline W}(|\mu|+|df_m|_{g_m})$,
$$
-\Delta_{g_\Sigma}H_{y,r}+\langle df_m,dH_{y,r}\rangle_{g_\Sigma}
\ge\frac{m-4}{2}H_{y,r}^{1+\frac{2}{m-4}}+\frac{|\nu(H_{y,r})|^2}{H_{y,r}}-C_{\mathrm{ker}},
$$
uniformly in $y$ and $r$. H\"older's inequality and Cauchy--Schwarz yield
$$
\Psi_{\mathcal B}^{1+\frac{2}{m-4}}\le 2^{\frac{2}{m-4}}\left(1+\sum_{\mathcal B}r^{m-8+\frac12} H_{y,r}^{1+\frac{2}{m-4}}\right),
\qquad
\frac{|\nu(\Psi_{\mathcal B})|^2}{\Psi_{\mathcal B}}\le\sum_{\mathcal B}r^{m-8+\frac12}\frac{|\nu(H_{y,r})|^2}{H_{y,r}}.
$$

Write
$$
c\coloneqq\frac{m-4}{4}\,2^{-\frac{2}{m-4}},\qquad C\coloneqq\frac12\left(C_{\mathrm{ker}}+\frac{m-4}{2}\right).
$$

Since $\sum\limits_{\mathcal B}r^{m-8+\frac12}\le1$, summing the kernel estimates yields
$$
-\Delta_{g_\Sigma}\Psi_{\mathcal B}+\langle df_m,d\Psi_{\mathcal B}\rangle_{g_\Sigma}
\ge 2c\Psi_{\mathcal B}^{1+\frac{2}{m-4}}+\frac{|\nu(\Psi_{\mathcal B})|^2}{\Psi_{\mathcal B}}-2C.
$$

Thus
$$
\begin{aligned}
&-\frac{\Delta_{g_\Sigma}\sqrt{\Psi_{\mathcal B}}-\langle df_m,d\sqrt{\Psi_{\mathcal B}}\rangle_{g_\Sigma}}{\sqrt{\Psi_{\mathcal B}}}\\
&=-\frac{\Delta_{g_\Sigma}\Psi_{\mathcal B}-\langle df_m,d\Psi_{\mathcal B}\rangle_{g_\Sigma}}{2\Psi_{\mathcal B}}+\frac14|d\omega_{\mathcal B}|_{g_\Sigma}^2\\
&\ge c\Psi_{\mathcal B}^{\frac{2}{m-4}}+\frac12|\nu(\omega_{\mathcal B})|^2+\frac14|d\omega_{\mathcal B}|_{g_\Sigma}^2-C.
\end{aligned}
$$

Finally, integration by parts yields \cref{eq:common-gradient}, since
$$
\begin{aligned}
&\int_{\Sigma_{\reg}}\left(|d\varphi|_{g_\Sigma}^2+\frac{\Delta_{g_\Sigma}\sqrt{\Psi_{\mathcal B}}-\langle df_m,d\sqrt{\Psi_{\mathcal B}}\rangle_{g_\Sigma}}{\sqrt{\Psi_{\mathcal B}}}\varphi^2\right)e^{-f_m}\,d\HH^{m-1}_{g_\Sigma}\\
&=\int_{\Sigma_{\reg}}\Psi_{\mathcal B}\left|d\left(\frac{\varphi}{\sqrt{\Psi_{\mathcal B}}}\right)\right|_{g_\Sigma}^2 e^{-f_m}\,d\HH^{m-1}_{g_\Sigma}\ge0.
\end{aligned}
$$

\end{proof}

\begin{lemma}\label{lem:simultaneous-barriers}
Let $K_1,\ldots,K_\ell$ be compact subsets of $S_0$. For each $i$, let $O_i\subset W$ be an open neighbourhood of $K_i$ in $V_m$. For any $R>1$ and $\delta>0$ there exist a family $\mathcal B$ as in \cref{eq:common-potential}, continuous functions $u_i:V_m\to[0,+\infty]$ locally Lipschitz where finite, and smooth nonnegative functions $A_i$ on $V_m$ such that
\begin{enumerate}[label=\textup{(E\arabic*)}]
\item\label{item:joint-poles} $K_i\subset\Int_{V_m} u_i^{-1}(\{+\infty\})$ and $\supp u_i\subset O_i$.
\item\label{item:joint-gradient} $2|du_i|_{g_m}\le u_i^2+A_i$ at $\HH^m_{g_m}$-almost every point where $u_i$ is finite.
\item\label{item:joint-sum} On $V_m$,
$$
\sum_{i=1}^\ell A_i\le\frac16\mathbf1_{\{\omega_{\mathcal B}\ge R\}}|d\omega_{\mathcal B}|_{g_m}^2+\delta\Psi_{\mathcal B}^{\frac{2}{m-4}}.
$$

\end{enumerate}
\end{lemma}

\begin{proof}
For $1\le i\le\ell$, choose $\chi_i\in C_c^\infty(O_i,[0,1])$ equal to $1$ near $K_i$. Write
$$
C_{\chi_i}\coloneqq 1+(m+1)\bigl(3(m-1)\bigr)^{\frac{m-1}{m+1}}\|d\chi_i\|_{L^\infty(V_m,g_m)}^{\frac{2m}{m+1}}.
$$

Young's inequality with exponents $\frac{2m}{m-1}$ and $\frac{2m}{m+1}$ yields
$$
2m|d\chi_i|_{g_m}s^{\frac{m-1}{m}}t^{\frac1m}\le\frac13s^2+C_{\chi_i} t^{\frac{2}{m+1}},\forall s,t\ge0.
$$

Fix $\kappa\in(0,1)$ so that
$$
\kappa^{\frac{2}{m+1}}\sum_{i=1}^{\ell}C_{\chi_i}\le\delta.
$$

Write $L(r)\coloneqq\log(5^{-\frac{m-4}{2}}r^{-\frac72})$ and fix $R_1>R$. Given $R_i$, choose a finite cover $\mathcal B_i$ of $K_i$ by balls centred in $K_i$ such that
$$
\sum_{B_r(y)\in\mathcal B_i}r^{m-8+\frac12}\le\frac1\ell,
$$
and, for each $B_r(y)\in\mathcal B_i$,
$$
2r<r_0,\qquad \overline B_{2r}(y)\subset\{\chi_i=1\},\qquad
L(r)>R_i+1,\qquad \kappa\exp\left(\frac{L(r)-R_i-1}{3}\right)>\frac4r.
$$

These conditions are possible since $K_i$ is compact, $\HH^{m-8+\frac12}(K_i)=0$ and $r\exp(\frac13L(r))\to\infty$ as $r\to 0$. Choose $M_i>R_i+2$ with $M_i>L(r)+1$ for every ball in $\mathcal B_i$. If $i<\ell$, choose $R_{i+1}>M_i$ and repeat. Write
$$
\mathcal B\coloneqq\bigcup_{i=1}^\ell\mathcal B_i.
$$

Choose $\eta_i\in C_c^\infty((R_i,M_i),[0,1])$ equal to $1$ on $[R_i+1,M_i-1]$. Define
$$
w_i\coloneqq\kappa\exp\left(\frac13\int_0^{\omega_{\mathcal B}}\eta_i(t)\,dt\right),\qquad
v_i\coloneqq\chi_i^m w_i,\qquad
A_i\coloneqq\frac16\eta_i(\omega_{\mathcal B})^2|d\omega_{\mathcal B}|_{g_m}^2+C_{\chi_i} w_i^{\frac{2}{m+1}}.
$$

For $B_r(y)\in\mathcal B_i$, write $d_y=\dist_{g_m}(\cdot,y)$ and 
$$
b_{y,r}\coloneqq
\begin{cases}
+\infty,&d_y\le r,\\
\frac{2}{d_y-r},&r<d_y<2r.
\end{cases}
$$

For each $x\in V_m$, let $u_i(x)$ be the maximum of $v_i(x)$ and all $b_{y,r}(x)$ with $B_r(y)\in\mathcal B_i$ and $x\in B_{2r}(y)$.

For each $B_r(y)\in\mathcal B_i$, on $\overline B_{2r}(y)$ we have
$$
\Psi_{\mathcal B}\ge r^{m-8+\frac12}(5r^2)^{-\frac{m-4}{2}}=e^{L(r)}.
$$

Since $R_i+1<L(r)<M_i-1$ and $\eta_i=1$ on $[R_i+1,M_i-1]$,
$$
\int_0^{\omega_{\mathcal B}}\eta_i(t)\,dt
\ge\int_{R_i+1}^{L(r)}\eta_i(t)\,dt=L(r)-R_i-1.
$$

Hence
$$
v_i=w_i\ge\kappa\exp\left(\frac{L(r)-R_i-1}{3}\right)>\frac4r,
$$
and
$$
b_{y,r}(x)\le\frac4r<v_i(x)\qquad\text{whenever}\quad\frac{3r}{2}\le d_y(x)<2r.
$$

In addition, $u_i$ is continuous and locally Lipschitz where finite, with
$$
K_i\subset\bigcup_{B_r(y)\in\mathcal B_i}B_r(y)\subset\Int_{V_m}u_i^{-1}(\{+\infty\}),\qquad
\supp u_i\subset\supp\chi_i\subset O_i.
$$

By the choice of $C_{\chi_i}$,
$$
\begin{aligned}
2|dv_i|_{g_m}
&\le\frac23v_i\eta_i(\omega_{\mathcal B})|d\omega_{\mathcal B}|_{g_m}+2m|d\chi_i|_{g_m}v_i^{\frac{m-1}{m}}w_i^{\frac1m}\\
&\le\frac23v_i^2+\frac16\eta_i(\omega_{\mathcal B})^2|d\omega_{\mathcal B}|_{g_m}^2+\frac13v_i^2+C_{\chi_i} w_i^{\frac{2}{m+1}}=v_i^2+A_i.
\end{aligned}
$$

By Rademacher's theorem, $u_i$ is differentiable at $\HH^m_{g_m}$-almost every point of $\{u_i<+\infty\}$. At each such point, $u_i$ and any function attaining the maximum have the same differential, so
$$
\begin{gathered}
2|du_i|_{g_m}=
\begin{cases}
2|dv_i|_{g_m}\le v_i^2+A_i & \text{if }u_i=v_i,\\
2|db_{y,r}|_{g_m}=b_{y,r}^2 & \text{if }u_i=b_{y,r},\quad r<d_y<2r
\end{cases}\\
\Longrightarrow\quad 2|du_i|_{g_m}\le u_i^2+A_i.
\end{gathered}
$$

The intervals $(R_i,M_i)\subset(R,\infty)$ are pairwise disjoint, so
$$
\sum_{i=1}^\ell\eta_i(\omega_{\mathcal B})^2\le\mathbf1_{\{\omega_{\mathcal B}\ge R\}}.
$$

Since $w_i\le\kappa\Psi_{\mathcal B}^{\frac13}$ and $\Psi_{\mathcal B}\ge1$, the choice of $\kappa$ yields
$$
\sum_{i=1}^\ell C_{\chi_i}w_i^{\frac2{m+1}}
\le\kappa^{\frac2{m+1}}\left(\sum_{i=1}^\ell C_{\chi_i}\right)\Psi_{\mathcal B}^{\frac2{3(m+1)}}
\le\delta\Psi_{\mathcal B}^{\frac2{m-4}}.
$$

Together these bounds imply \ref{item:joint-sum}.
\end{proof}

\subsection{Modification of the coordinate potentials}\label{subsec:coordinate-potentials}

\begin{proof}[Proof of \cref{prop:singular-absorption}]
For any $\widehat t_j$ agreeing with $t_j$ on $t_j^{-1}(\{\pm1\})$, we have
$$
V_m\setminus C_m=\bigcup_{j=1}^{m-3}\Int_{V_m}t_j^{-1}(\{\pm1\})\subset P.
$$

Thus it suffices to show $S_0\subset P$ for \ref{item:sing-cover}. If $S_0=\varnothing$, take
$$
\widehat\mu_j=\mu_j,\qquad \widehat s_j=s_j,\qquad
\widehat t_j(x)=
\begin{cases}
\frac{2}{\pi}\arctan\mu_j(x),&x\in U_j^{(m)},\\
t_j(x),&x\notin U_j^{(m)}.
\end{cases}
$$

Suppose $S_0\ne\varnothing$. Since $\dim_{\HH}S\le m-8<m-3$, the locally Lipschitz map
$$
(\mu_1,\ldots,\mu_{m-3}):S\cap\bigcap_{j=1}^{m-3}U_j^{(m)}\longrightarrow\R^{m-3}
$$
has image of Lebesgue measure zero. Fix $\theta>1$ sufficiently close to $1$ and choose $a=(a_1,\ldots,a_{m-3})$ sufficiently close to $0$ outside this image. Define
$$
\widetilde\mu_j\coloneqq\theta(\mu_j-a_j)\quad\text{on }U_j^{(m)},\qquad \widetilde{s}_j\coloneqq\theta s_j+\frac{\theta^2 a_j^2}{(1-\lambda)(\theta-1)}.
$$

For each $\varphi\in C_c^\infty(\Sigma_{\reg}\cap W)$, write
$$
\widetilde{Q}(\varphi)\coloneqq Q(\varphi)-\int_{\Sigma_{\reg}}\Bigl(\sum_{j=1}^{m-3}(\widetilde{s}_j-s_j)\Bigr)\varphi^2 e^{-f_m}\,d\HH^{m-1}_{g_\Sigma}.
$$

By \ref{item:cube-riccati},
$$
\begin{aligned}
2|d\widetilde\mu_j|_{g_m}
&=\theta\,2|d\mu_j|_{g_m}
\le\frac{\theta\mu_j^2}{1-\lambda}+\theta s_j\\
&=\frac{\widetilde\mu_j^2}{1-\lambda}+\widetilde{s}_j
-\frac{\theta(\theta-1)}{1-\lambda}\left(\mu_j-\frac{\theta a_j}{\theta-1}\right)^2\\
&\le\frac{\widetilde\mu_j^2}{1-\lambda}+\widetilde{s}_j,\qquad\text{on } U_j^{(m)},
\end{aligned}
$$
$$
\sum_{j=1}^{m-3}(\widetilde{s}_j-s_j)
=(\theta-1)\sum_{j=1}^{m-3}s_j+\frac{\theta^2|a|^2}{(1-\lambda)(\theta-1)}
<\frac{\varepsilon}{8}+\frac{\varepsilon}{8}=\frac{\varepsilon}{4}.$$

Thus by \cref{eq:cube-stability},
$$
\widetilde{Q}(\varphi)
\ge\left(\frac{\varepsilon}{2}-\frac{\varepsilon}{4}\right)
\int_{\Sigma_{\reg}}\varphi^2 e^{-f_m}\,d\HH^{m-1}_{g_\Sigma}
=\frac{\varepsilon}{4}\int_{\Sigma_{\reg}}\varphi^2 e^{-f_m}\,d\HH^{m-1}_{g_\Sigma}.
$$
 
For each $1\le j\le m-3$, extend $\widetilde\mu_j$ to $V_m$ by assigning the value $\pm\infty$ on the face $t_j^{-1}(\{\pm1\})$. Define its positive and negative regions by
$$
\mathcal N_j^+\coloneqq\widetilde\mu_j^{-1}((0,+\infty]),\qquad \mathcal N_j^-\coloneqq\widetilde\mu_j^{-1}([-\infty,0)).
$$

Then $\{\mathcal N_j^\pm\}_{1\le j\le m-3}$ is an open cover of $S_0$. Indeed, a point of $S_0$ either lies on one of these faces or has at least one nonzero coordinate $\widetilde\mu_j$, by the choice of $a$.

By compactness of the unit sphere bundle over $\overline W$, choose $C_{\mathrm{stab}}>0$ such that for every unit vector $\nu$ over $\overline W$,
$$
\operatorname{Ric}_{g_m}(\nu,\nu)+D^2_{g_m}f_m(\nu,\nu)+\nu(\mu)\ge -C_{\mathrm{stab}}.
$$

For the zeroth-order term of $\widetilde Q$, the Gauss equation and the tangential Laplacian identity yield
$$
\begin{aligned}
\cS_{f_m|_{\Sigma_{\reg}}}^{m-1,\frac{\lambda}{1-\lambda}}(g_\Sigma)+|A|^2
&=R_{g_m}-2\operatorname{Ric}_{g_m}(\nu,\nu)+H_\Sigma^2\\
&\quad+2\bigl(\Delta_{g_m}f_m-D^2_{g_m}f_m(\nu,\nu)-H_\Sigma\nu(f_m)\bigr)\\
&\quad-\frac{1-(m-1)\lambda}{1-m\lambda}\bigl(|df_m|_{g_m}^2-\nu(f_m)^2\bigr).
\end{aligned}
$$

Since $H_\Sigma=\mu+\nu(f_m)$, the right-hand side is bounded on $\Sigma_{\reg}\cap W$ by the smooth ambient data on $\overline W$ and $|\nu|_{g_m}=1$. Thus for some $C_{\mathrm{Gauss}}>0$ independent of $\mathcal B$,
$$
\cS_{f_m|_{\Sigma_{\reg}}}^{m-1,\frac{\lambda}{1-\lambda}}(g_\Sigma)+|A|^2-\tau-\sum_{j=1}^{m-3}(\widetilde{s}_j-s_j)\ge -C_{\mathrm{Gauss}}.
$$

The definition of $\widetilde Q$ and the second variation imply
$$
\begin{aligned}
\widetilde Q(\varphi)&\ge 2\int_{\Sigma_{\reg}}|d\varphi|^2 e^{-f_m}\,d\HH^{m-1}_{g_\Sigma}-\int_{\Sigma_{\reg}}|A|^2\varphi^2 e^{-f_m}\,d\HH^{m-1}_{g_\Sigma}\\
&\quad-C_{\mathrm{Gauss}}\int_{\Sigma_{\reg}}\varphi^2 e^{-f_m}\,d\HH^{m-1}_{g_\Sigma}\\
&\ge \int_{\Sigma_{\reg}}|d\varphi|^2 e^{-f_m}\,d\HH^{m-1}_{g_\Sigma}-(C_{\mathrm{stab}}+C_{\mathrm{Gauss}})\int_{\Sigma_{\reg}}\varphi^2 e^{-f_m}\,d\HH^{m-1}_{g_\Sigma}.
\end{aligned}
$$

By \cref{eq:common-gradient} and the two lower bounds for $\widetilde Q$, we obtain
$$
\begin{aligned}
&\min\left\{\frac14,c\right\}\int_{\Sigma_{\reg}}\left(|d\omega_{\mathcal B}|_{g_m}^2+\Psi_{\mathcal B}^{\frac{2}{m-4}}\right)\varphi^2e^{-f_m}\,d\HH^{m-1}_{g_\Sigma}\\
&\le\int_{\Sigma_{\reg}}\left(|d\varphi|_{g_\Sigma}^2+C\varphi^2\right)e^{-f_m}\,d\HH^{m-1}_{g_\Sigma}\\
&\le\widetilde Q(\varphi)+(C+C_{\mathrm{stab}}+C_{\mathrm{Gauss}})\int_{\Sigma_{\reg}}\varphi^2e^{-f_m}\,d\HH^{m-1}_{g_\Sigma}\\
&\le\left(1+\frac{4(C+C_{\mathrm{stab}}+C_{\mathrm{Gauss}})}{\varepsilon}\right)\widetilde Q(\varphi).
\end{aligned}
$$

Hence
\begin{equation}\label{eq:global-log}
\int_{\Sigma_{\reg}}\left(|d\omega_{\mathcal B}|_{g_m}^2+\Psi_{\mathcal B}^{\frac{2}{m-4}}\right)\varphi^2e^{-f_m}\,d\HH^{m-1}_{g_\Sigma}
\le C_0\widetilde Q(\varphi),
\end{equation}
where
$$
C_0\coloneqq\max\left\{4,\frac1c\right\}\left(1+\frac{4(C+C_{\mathrm{stab}}+C_{\mathrm{Gauss}})}{\varepsilon}\right)
$$
depends on $\varepsilon$ and the fixed data, independently of $\mathcal B$.

We claim that for all sufficiently large $R$, uniformly in $\mathcal B$,
$$
\frac16\int_{\Sigma_{\reg}\cap\{\omega_{\mathcal B}\ge R\}}|d\omega_{\mathcal B}|_{g_m}^2\varphi^2e^{-f_m}\,d\HH^{m-1}_{g_\Sigma}\le\frac34\widetilde Q(\varphi).
$$

Fix a smooth function $\gamma:\R\to[0,\frac\pi2]$ equal to $0$ on $(-\infty,\frac12]$ and to $\frac\pi2$ on $[1,\infty)$. For $R>1$, write
$$
\xi=\sin\gamma\left(\frac{\omega_{\mathcal B}}{R}\right),\qquad
\zeta=\cos\gamma\left(\frac{\omega_{\mathcal B}}{R}\right).
$$

Write
$$
C_1\coloneqq 2C_0\|\gamma'\|_{L^\infty(\R)}^2,\qquad
C_2\coloneqq C+C_{\mathrm{stab}}+C_{\mathrm{Gauss}},
$$
where $C$ is the constant in \cref{eq:common-gradient}. Both constants are independent of $R$ and $\mathcal B$. Using $\xi^2+\zeta^2=1$, $\widetilde Q(\zeta\varphi)\ge0$ and \cref{eq:global-log}, we obtain
$$
\begin{aligned}
\widetilde Q(\xi\varphi)
&\le\widetilde Q(\xi\varphi)+\widetilde Q(\zeta\varphi)\\
&=\widetilde Q(\varphi)+\frac{2}{R^2}\int_{\Sigma_{\reg}}\gamma'\left(\frac{\omega_{\mathcal B}}{R}\right)^2|d\omega_{\mathcal B}|_{g_\Sigma}^2\varphi^2e^{-f_m}\,d\HH^{m-1}_{g_\Sigma}\\
&\le\left(1+\frac{C_1}{R^2}\right)\widetilde Q(\varphi).
\end{aligned}
$$

On $\supp\xi$ we have $\Psi_{\mathcal B}^{\frac{2}{m-4}}\ge e^{\frac{R}{m-4}}$. Applying \cref{eq:common-gradient} to $\xi\varphi$ and using the gradient bound for $\widetilde Q$, we obtain
$$
\begin{aligned}
\frac14\int_{\Sigma_{\reg}\cap\{\omega_{\mathcal B}\ge R\}}|d\omega_{\mathcal B}|_{g_m}^2\varphi^2e^{-f_m}\,d\HH^{m-1}_{g_\Sigma}
&\le\widetilde Q(\xi\varphi)+C_2\int_{\Sigma_{\reg}}\xi^2\varphi^2 e^{-f_m}\,d\HH^{m-1}_{g_\Sigma}\\
&\le\left(1+\frac{C_1}{R^2}+C_0C_2e^{-\frac{R}{m-4}}\right)\widetilde Q(\varphi).
\end{aligned}
$$

Fix $R$ large enough that the last coefficient is at most $\frac98$, and choose $\delta>0$ with $C_0\delta\le\frac1{12}$. Both choices precede the choice of $\mathcal B$.

By compactness, the open cover of $S_0$ by $W\cap\mathcal N_j^\pm$ admits a compact refinement
$$
K_j^\pm\subset S_0\cap\mathcal N_j^\pm,\qquad S_0=\bigcup_{j=1}^{m-3}(K_j^+\cup K_j^-).
$$

Apply \cref{lem:simultaneous-barriers} to the pairs $(K_j^\pm,W\cap\mathcal N_j^\pm)$ and denote the resulting functions by $u_j^\pm,A_j^\pm$. Write $A_j=A_j^++A_j^-$. By \ref{item:joint-sum} and \cref{eq:global-log},
$$
\int_{\Sigma_{\reg}}\left(\sum_{j=1}^{m-3}A_j\right)\varphi^2e^{-f_m}\,d\HH^{m-1}_{g_\Sigma}
\le\left(\frac16\cdot4\cdot\frac98+\frac1{12}\right)\widetilde Q(\varphi)=\frac56\widetilde Q(\varphi).
$$

Define
$$
q_j=
\begin{cases}
\max\{\widetilde\mu_j,u_j^+\},&\text{on }\mathcal N_j^+,\\
\min\{\widetilde\mu_j,-u_j^-\},&\text{on }\mathcal N_j^-,\\
0,&\text{elsewhere},
\end{cases}
\qquad \widehat U_j=\{x\in V_m:|q_j(x)|<\infty\}.
$$

By \ref{item:joint-poles}, $q_j$ agrees with $\widetilde\mu_j$ near the boundary of each sign region and preserves its infinite values. Thus $q_j$ is continuous and locally Lipschitz on $\widehat U_j$. By \ref{item:joint-gradient} and $0<\lambda<1$,
$$
2|dq_j|_{g_m}\le\frac{q_j^2}{1-\lambda}+\widetilde s_j+A_j
\qquad\HH^m_{g_m}\text{-a.e. on }\widehat U_j .
$$

Write $\varepsilon_0=\frac{\varepsilon}{96(m-3)}$. Apply \cref{lem:smooth-lipschitz} to $q_j$ on $\widehat U_j$ with
$$
h=\frac12\left(\frac{q_j^2}{1-\lambda}+\widetilde s_j+A_j\right),\qquad
\text{tolerance }\min\left\{1,\frac{\varepsilon_0(1-\lambda)}{1+2|q_j|},\frac{\varepsilon_0}{2}\right\}.
$$

Since $|\widehat\mu_j+q_j|\le 1+2|q_j|$, the resulting $\widehat\mu_j\in C^\infty(\widehat U_j)$ satisfies
$$
|\widehat\mu_j-q_j|<1,\qquad
\frac{|\widehat\mu_j^2-q_j^2|}{1-\lambda}<\varepsilon_0,\qquad
2|d\widehat\mu_j|_{g_m}\le\frac{q_j^2}{1-\lambda}+\widetilde s_j+A_j+\varepsilon_0 .
$$

Define
$$
\widehat s_j=\widetilde s_j+A_j+2\varepsilon_0,\qquad
\widehat t_j(x)=
\begin{cases}
\frac2\pi\arctan\widehat\mu_j(x),&x\in\widehat U_j,\\
\pm1,&q_j(x)=\pm\infty .
\end{cases}
$$

The signed limits are unchanged. On $\widehat U_j$,
$$
2|d\widehat\mu_j|_{g_m}\le\frac{\widehat\mu_j^2}{1-\lambda}+\widehat s_j,\qquad
|d\widehat t_j|_{g_m}\le\frac1\pi\left(\frac1{1-\lambda}+\max_{V_m}\widehat s_j\right).
$$

The Lipschitz bound extends along chart segments by continuity, since $\widehat t_j$ takes only the values $\pm1$ off $\widehat U_j$. This proves \ref{item:sing-riccati}. By \ref{item:joint-poles},
$$
K_j^\pm\subset\Int_{V_m} (u_j^\pm)^{-1}(\{+\infty\})\subset\Int_{V_m}\widehat t_j^{-1}(\{\pm1\})\subset P,
$$
and hence
$$
S\subset S_0\cup(V_m\setminus C_m)\subset P.
$$

This proves \ref{item:sing-cover}. Finally, integration by parts yields
$$
\begin{aligned}
\int_{\Sigma_{\reg}}\varphi\mathcal L\varphi\,e^{-f_m}\,d\HH^{m-1}_{g_\Sigma}
&=\widetilde Q(\varphi)-\int_{\Sigma_{\reg}}\left(\sum_{j=1}^{m-3}A_j+\frac{\varepsilon}{48}\right)\varphi^2e^{-f_m}\,d\HH^{m-1}_{g_\Sigma}\\
&\ge\left(1-\frac56-\frac1{12}\right)\widetilde Q(\varphi)\ge0.
\end{aligned}
$$

This proves \ref{item:sing-op}.
\end{proof}

\subsection{Smooth replacement and one-step descent}\label{subsec:one-step}

\begin{proposition}\label{prop:smooth-replacement}
Let $4\le m\le n$ and $K'=\Sigma\setminus P$. Then $K'$ is a compact subset of $\Sigma_{\reg}\cap W$. There is a smooth function $\rho:V_m\to I$ with $0$ a regular value of both $\rho$ and $\rho|_{\partial V_m}$ such that, for
$$
V_{m-1}=\rho^{-1}(0),\qquad T_{m-1}=(\widehat t_1,\ldots,\widehat t_{m-3})|_{V_{m-1}},
$$
the following hold.
\begin{enumerate}[label=\textup{(F\arabic*)}]
\item\label{item:rep-man} There exists an open neighborhood $U_0\subset W$ of $K'$ in $V_m$ such that
$$
V_{m-1}\cap U_0=\Sigma_{\reg}\cap U_0,\qquad V_{m-1}\setminus P=\Sigma\setminus P=K'.
$$

\item\label{item:rep-cap} $T_{m-1}$ is a map of pairs and, with the orientation of \cref{lem:cube-cut},
$$
(\iota_{m-1})_*z(T_{m-1})=(\iota_m)_*z(T_m)=z(T).
$$

\end{enumerate}
\end{proposition}

\begin{proof}
Since the original faces retain their signs, \ref{item:min-barrier} and \ref{item:sing-cover} imply
$$
K'=\Sigma\setminus P\subset\Sigma\cap C_m\subset W,\qquad
K'\cap S\subset S\setminus P=\varnothing .
$$

As $P$ is open and $\Sigma$ is compact, $K'$ is compact. See \cref{fig:smooth-replacement}.

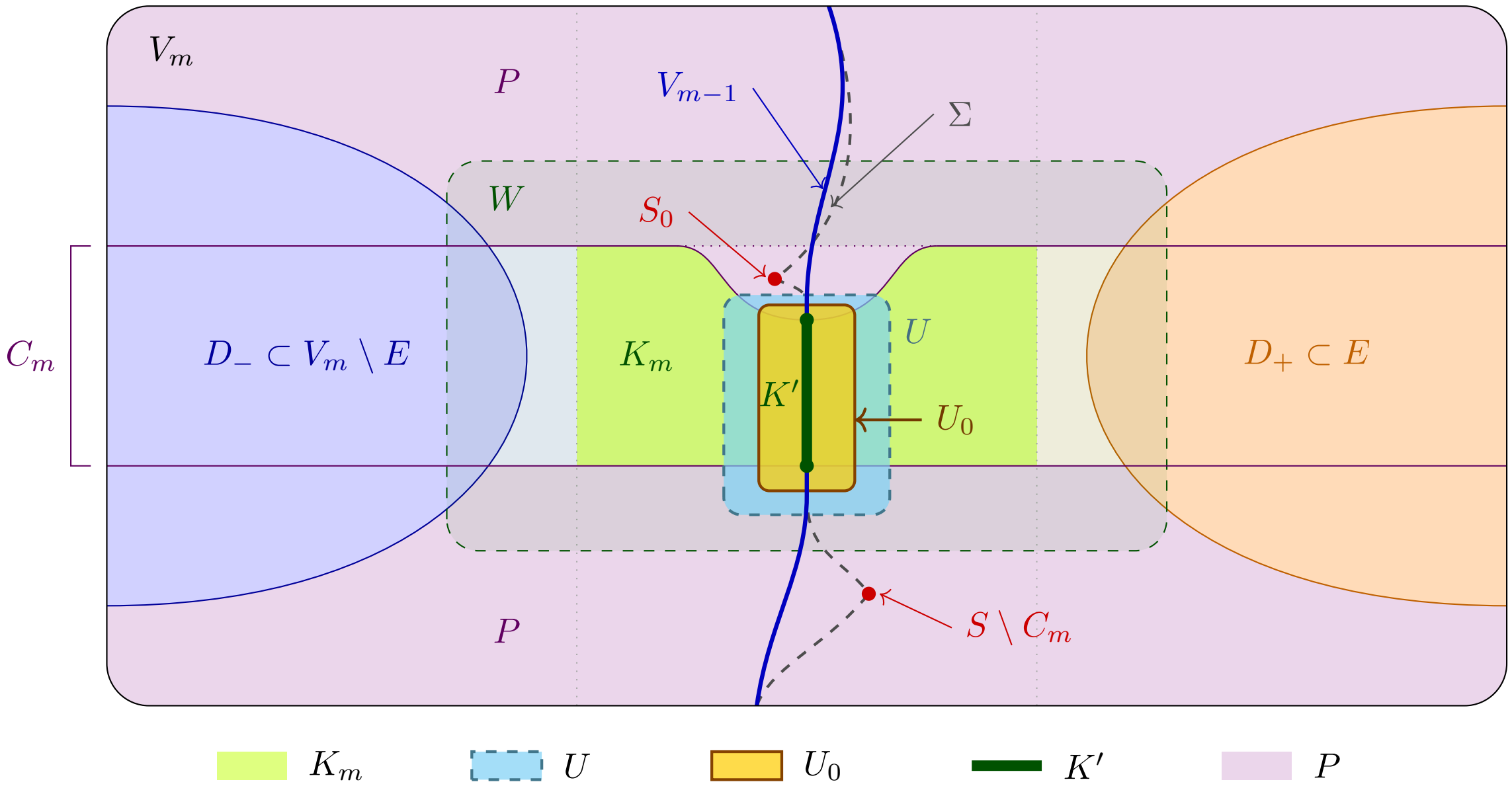
\begin{figure}[htbp]
\centering
\begin{tikzpicture}[font=\small]
\colorlet{neg}{blue!60!black}
\colorlet{posface}{orange!75!black}
\colorlet{core}{green!32!black}
\colorlet{pole}{violet!75!black}
\begin{scope}
\clip[rounded corners=12pt] (0,0) rectangle (14,7);
\fill[blue!6] (0,0) rectangle (4.7,7);
\fill[orange!8] (9.3,0) rectangle (14,7);
\fill[violet!16] (0,0) rectangle (14,2.4) (0,4.6) rectangle (14,7);
\fill[lime!50!white] (4.7,2.4) rectangle (9.3,4.6);
\draw[gray!65,dotted] (4.7,0)--(4.7,7) (9.3,0)--(9.3,7);
\draw[neg,fill=blue!18] (0,1)..controls(5.6,1) and (5.6,6)..(0,6);
\draw[posface,fill=orange!28] (14,1)..controls(8.4,1) and (8.4,6)..(14,6);
\draw[core,dashed,rounded corners=9pt,fill=green!50!black,fill opacity=.07] (3.4,1.55) rectangle (10.6,5.45);
\draw[pole,fill=violet!16] (5.7,4.6)..controls(6.2,4.6) and (6.1,3.86)..(7,3.86)..controls(7.9,3.86) and (7.8,4.6)..(8.3,4.6);
\draw[pole,thin] (0,2.4)--(14,2.4) (0,4.6)--(5.7,4.6) (8.3,4.6)--(14,4.6);
\draw[pole,dotted] (5.7,4.6)--(8.3,4.6);
\draw[cyan!45!black,thick,dashed,fill=cyan!45,fill opacity=.68,rounded corners=5pt] (6.17,1.91) rectangle (7.83,4.11);
\draw[orange!52!black,thick,fill=yellow!65!orange,fill opacity=.73,rounded corners=3pt] (6.52,2.15) rectangle (7.48,4.01);
\draw[black!70,thick,dashed] (6.5,0)..controls(6.65,.4) and (7.2,.6)..(7.62,1.12)..controls(7.39,1.45) and (7,1.5)..(7,2.1)--(7,4.03)..controls(7,4.16) and (6.87,4.19)..(6.68,4.27)..controls(7.48,4.86) and (7.62,5.8)..(7.22,7);
\draw[blue!75!black,very thick] (6.5,0)..controls(6.62,.85) and (7,1.35)..(7,2.1)--(7,4.03)..controls(7,5.15) and (7.63,5.8)..(7.22,7);
\draw[core,line width=3pt] (7,2.4)--(7,3.86);
\fill[core] (7,2.4) circle(2pt) (7,3.86) circle(2pt);
\fill[red!80!black] (6.68,4.27) circle(2pt) (7.62,1.12) circle(2pt);
\end{scope}
\draw[rounded corners=12pt] (0,0) rectangle (14,7);
\draw[pole] (-.16,2.4)--(-.36,2.4)--(-.36,4.6)--(-.16,4.6);
\node[pole,left] at (-.36,3.5) {$C_m$};
\node at (.65,6.55) {$V_m$};
\node[neg] at (2,3.5) {$D_-\subset V_m\setminus E$};
\node[posface] at (12,3.5) {$D_+\subset E$};
\node[core] at (4,5.08) {$W$};
\node[core] at (5.4,3.5) {$K_m$};
\node[core] at (6.73,3.13) {$K'$};
\node[cyan!40!black,right] at (7.84,3.75) {$U$};
\draw[orange!45!black,thick,<-] (7.48,2.86)--(8.15,2.86) node[right] {$U_0$};
\node[pole] at (4,6.25) {$P$};
\node[pole] at (4,.75) {$P$};
\draw[red!80!black,<-] (6.59,4.29)--(5.82,4.94) node[left] {$S_0$};
\draw[red!80!black,<-] (7.73,1.12)--(8.45,.78) node[right] {$S\setminus C_m$};
\draw[black!70,<-] (7.24,4.99)--(8.27,5.92) node[right] {$\Sigma$};
\draw[blue!75!black,<-] (7.16,5.17)--(6.46,6.18) node[left] {$V_{m-1}$};
\begin{scope}[yshift=-6mm]
\fill[lime!50!white] (1.1,-.14) rectangle (1.8,.14);
\node[right] at (1.88,0) {$K_m$};
\draw[cyan!45!black,thick,dashed,fill=cyan!32] (3.65,-.14) rectangle (4.35,.14);
\node[right] at (4.43,0) {$U$};
\draw[orange!52!black,thick,fill=yellow!65!orange,fill opacity=.73] (6.05,-.14) rectangle (6.75,.14);
\node[right] at (6.83,0) {$U_0$};
\draw[core,line width=3pt] (8.65,0)--(9.35,0);
\node[right] at (9.43,0) {$K'$};
\fill[violet!16] (11.15,-.14) rectangle (11.85,.14);
\node[right] at (11.93,0) {$P$};
\end{scope}
\end{tikzpicture}
\caption{Smooth replacement in the configuration of \cref{fig:face-barriers}. The pole region $P$ (violet) contains $V_m\setminus C_m$ and extends into $C_m$ to cover $S_0$. The original separator $\Sigma$ (dashed) and $V_{m-1}$ (blue) coincide on $U_0$. Their common part outside $P$ is $K'$ (green).}
\label{fig:smooth-replacement}
\end{figure}

By two-sidedness and compactness of $K'$, choose an open neighborhood $U\subset W$ of $K'$ with smooth signed distance
$$
s_\Sigma(x)=
\begin{cases}
(2\cdot\mathbf1_E(x)-1)\dist_{g_m}(x,\Sigma),&x\in U\setminus\Sigma,\\
0,&x\in U\cap\Sigma,
\end{cases}
\qquad |s_\Sigma|<1,\qquad |ds_\Sigma|_{g_m}=1.
$$

Take $U=\varnothing$ if $K'=\varnothing$. Choose a smooth partition of unity $(\alpha,\beta,\gamma)$ with
$$
\supp\alpha\subset U,\qquad \supp\beta\subset V_m\setminus\Sigma,\qquad
\supp\gamma\subset P\setminus(C_m\setminus W).
$$

For $|t|<1$, define
$$
\rho_t\coloneqq\alpha s_\Sigma+\beta(2\cdot\mathbf1_E-1)+t\gamma,\qquad
U_0\coloneqq U\setminus(\supp\beta\cup\supp\gamma),
$$
where $\alpha s_\Sigma$ is extended by zero outside $U$.

Then $K'\subset U_0$ and
$$
\rho_t=s_\Sigma\quad\text{on }U_0,\qquad
\rho_t=2\cdot\mathbf1_E-1\quad\text{on }C_m\setminus W.
$$

On $\{\gamma=0\}\setminus\Sigma$, $(2\cdot\mathbf1_E-1)\rho_t>0$. Thus
$$
\rho_t(x)=\gamma(x)=0
\ \Longrightarrow\ x\in\Sigma\cap U,\quad \alpha(x)=1,\quad d\rho_t(x)=ds_\Sigma(x)\ne0,
$$
since $d\beta(x)=d\gamma(x)=0$ at these interior minima.

On $\{\gamma>0\}$, write
$$
F\coloneqq-\frac{\alpha s_\Sigma+\beta(2\cdot\mathbf1_E-1)}{\gamma},\qquad
\rho_t=\gamma(t-F),\qquad d\rho_t=-\gamma\,dF\quad\text{on }\{F=t\}.
$$

By Sard's theorem, choose $t\in(-1,1)$ regular for both $F$ and its restriction to $\partial V_m\cap\{\gamma>0\}$. Then $0$ is regular for $\rho=\rho_t$ and $\rho|_{\partial V_m}$. Since $\gamma=0$ off $P$, we obtain \ref{item:rep-man},
$$
\rho^{-1}(0)\cap U_0=\Sigma_{\reg}\cap U_0,\qquad
\rho^{-1}(0)\setminus P=\Sigma\setminus P=K'.
$$

For $x\in\partial V_m$, preservation of the original faces and \ref{item:min-barrier} yield
$$
\begin{aligned}
x\notin C_m&\ \Longrightarrow\ \widehat t_j(x)=t_j(x)=\pm1\quad\text{for some }j\le m-3,\\
x\in C_m&\ \Longrightarrow\ x\in C_m\setminus W
\ \Longrightarrow\ \rho(x)=2\cdot\mathbf1_E(x)-1=t_{m-2}(x)=\pm1.
\end{aligned}
$$

Hence for $0\le s\le1$,
$$
H_s\coloneqq(1-s)T_m+s(\widehat t_1,\ldots,\widehat t_{m-3},\rho),\qquad
H_s(\partial V_m)\subset\partial I^{m-2}.
$$

On $\partial V_{m-1}$ we have $H_1=(T_{m-1},0)$, so $T_{m-1}(\partial V_{m-1})\subset\partial I^{m-3}$. By \cref{lem:cube-cut} and homotopy invariance,
$$
(\iota_{m-1})_*z(T_{m-1})=(\iota_m)_*z(H_1)=(\iota_m)_*z(T_m)=z(T).
$$

This proves \ref{item:rep-cap}.
\end{proof}

\begin{proposition}\label{prop:one-step}
For $4\le m\le n$, let $V_{m-1}$ and $T_{m-1}$ be as in \cref{prop:smooth-replacement}. Define
$$
h_{m-1}=(\widehat\mu_j|_{U_j^{(m-1)}})_{j=1}^{m-3},\qquad
\eta_{m-1}=(\widehat s_j|_{V_{m-1}})_{j=1}^{m-3},\qquad
\sigma_{m-1}=\sigma_m-\varepsilon .
$$

There exists $f_{m-1}\in C^\infty(V_{m-1})$ such that $\mathcal D_{m-1}=(V_{m-1},T_{m-1};f_{m-1},h_{m-1},\eta_{m-1},\sigma_{m-1})$ is a cube datum with the same parameter $\lambda$.
\end{proposition}

\begin{proof}
Since $U_j^{(m-1)}=V_{m-1}\cap\widehat U_j$, its relative closure misses $\Int_{V_m}\widehat t_j^{-1}(\{\pm1\})$. Thus
$$
K_{m-1}=\bigcap_{j=1}^{m-3}\overline{U_j^{(m-1)}}^{\,V_{m-1}}
\subset V_{m-1}\setminus P=K'\subset\Int V_{m-1}.
$$

By \ref{item:rep-man}, choose a relatively compact smooth open neighborhood $N$ of $K'$ in $\Sigma_{\reg}\cap W$ on which $V_{m-1}$ and $\Sigma_{\reg}$ coincide.

On each component of $N$, let $\psi>0$ be a first eigenfunction of $\mathcal L$, with Dirichlet conditions on any boundary. By \ref{item:sing-op} the first eigenvalue is nonnegative. Choose $\chi\in C_c^\infty(N)$ equal to $1$ near $K'$ and define
$$
f_{m-1}=f_m|_{V_{m-1}}-\chi\log\psi,
$$
extending the second term by zero. On $N$, completing the square yields
\begin{equation}\label{eq:cube-weight-change}
\begin{aligned}
\cS_{f_m-\log\psi}^{m-1,\lambda}(g_\Sigma)
&=\sigma_{m-1}+\sum_{j=1}^{m-3}\widehat s_j+\frac{\mathcal L\psi}{\psi}\\
&\quad+\frac{1-m\lambda}{1-(m-1)\lambda}
 \left|d\log\psi+\frac{\lambda}{1-m\lambda}df_m\right|_{g_\Sigma}^2\\
&\ge\sigma_{m-1}+\sum_{j=1}^{m-3}\widehat s_j .
\end{aligned}
\end{equation}

This proves \ref{item:cube-reserve} on $K_{m-1}$. The endpoint limits persist under restriction, and
$$
2|d(\widehat\mu_j|_{U_j^{(m-1)}})|_{g_{m-1}}
\le2|d\widehat\mu_j|_{g_m}
\le\frac{\widehat\mu_j^2}{1-\lambda}+\widehat s_j .
$$

The remaining assertions follow from \ref{item:sing-riccati}, \ref{item:rep-man} and \ref{item:rep-cap}.
\end{proof}

\subsection{Completion of the spherical-fibre proof}\label{subsec:proof-spherical}

\begin{proof}[Proof of \cref{thm:spherical-fibres}]
We may assume $z(T)\ne0$. Starting with $\mathcal D_n$ from \cref{subsec:cube-datum}, apply \cref{prop:one-step} for $m=n,\ldots,4$ with $\varepsilon=\frac{\sigma_n}{2(n-2)}$ at each step. We reach a three-dimensional datum with
$$
\sigma_3=\sigma_n-\frac{(n-3)\sigma_n}{2(n-2)}>\frac{\sigma_n}{2},\qquad
(\iota_3)_*z(T_3)=z(T).
$$

For $n=3$ the initial datum already has these properties.

Apply \cref{prop:face-barriers,prop:weighted-minimizer} with
$$
m=3,\qquad C_3=V_3,\qquad \varepsilon=\sigma_3-\frac{\sigma_n}{2},\qquad \tau=\frac{\sigma_n}{2}.
$$

By \ref{item:min-barrier} and \ref{item:min-reg}, $V_2=\Sigma\subset W\subset\Int V_3$ is a closed smooth surface. The partition of unity in the proof of \cref{prop:smooth-replacement} with $P=\varnothing$ yields a smooth $\rho:V_3\to I$ with regular zero level $V_2$ and $\rho=T_3$ on $\partial V_3$. Orient $V_2$ by the Thom class of $0\in I$. Then
$$
(\iota_2)_*[V_2]_{\Z}
=(\iota_3)_*\bigl([V_3,\partial V_3]_{\Z}\frown\rho^*\omega_1\bigr)
=(\iota_3)_*z(T_3)=z(T).
$$

By \cref{eq:cube-stability}, the operator
$$
\mathcal L=-2\Delta_{g_2}+2\langle df_3,d(\cdot)\rangle_{g_2}
+\cS_{f_3|_{V_2}}^{2,\frac{\lambda}{1-\lambda}}(g_2)-\frac{\sigma_n}{2}
$$
has nonnegative quadratic form on $V_2$. On each component take a positive first eigenfunction $\psi$ and write $f_2=f_3|_{V_2}-\log\psi$. By the identity in \cref{eq:cube-weight-change} with $m=3$ and empty sum,
$$
R_{g_2}+2\Delta_{g_2}f_2-\frac{1-\lambda}{1-2\lambda}|df_2|_{g_2}^2\ge\frac{\sigma_n}{2}.
$$

For each connected component $C$ of $V_2$, integration and Gauss--Bonnet yield
$$
4\pi\chi(C)=\int_C R_{g_2}\,d\HH^2_{g_2}
\ge\frac{\sigma_n}{2}\HH^2_{g_2}(C)+\frac{1-\lambda}{1-2\lambda}\int_C|df_2|_{g_2}^2\,d\HH^2_{g_2}>0 .
$$

Thus every component is an oriented sphere, so $z(T)=(\iota_2)_*[V_2]_{\Z}\in\Sph_2(V)$.
\end{proof}

\section{Proof of the SYS cube inequality}\label{sec:cube-proof}

\subsection{Reduction to the spherical-fibre theorem}\label{subsec:reduction}

\begin{proof}[Proof of \cref{eq:sys-cube} in \cref{thm:sys-cube}]
Choose a smooth map $\Theta:M\to\T^{n-k-2}$ whose circle coordinates represent the defining one-classes of $M$. For the product orientation class $\eta_{\T}$, write
$$
z_M=[M]_{\Z}\frown\Theta^*\eta_{\T}\notin\Sph_2(M).
$$

We pull back the full Euclidean covering of the torus. This lets us recover $z_M$ in integral homology from a compact domain upstairs.

Define
$$
\widehat V=\{(x,v)\in V\times\R^{n-k-2}:\Theta(f(x))=\pi_{\T}(v)\},\qquad
\pi(x,v)=x,\qquad \Phi(x,v)=v .
$$

With the lifted metric $\pi^*g$ and the lifted orientation, we have
$$
\begin{tikzcd}[row sep=large, column sep=large]
\widehat V \arrow[r, "\Phi"] \arrow[d, "\pi"'] & \R\mathrlap{{}^{n-k-2}} \arrow[d, "\pi_{\T}"] \\
V \arrow[r, "\Theta\circ f"'] & \T\mathrlap{{}^{n-k-2}}
\end{tikzcd}
$$
The map $\Phi$ is proper since $\widehat V$ is closed in $V\times\R^{n-k-2}$ and $V$ is compact. For the standard flat torus, $|d\Phi_j|_{\pi^*g}\le C_\Phi$ with $C_\Phi=1+\max\limits_V|d(\Theta\circ f)|$, independently of $L$ and $\eta$.

Fix $L>0$ and $0<\eta<1$. For $a>0$ define
$$
c_a(s)=
\begin{cases}
-1,&s\le-a,\\
\frac{s}{a},&|s|<a,\\
1,&s\ge a .
\end{cases}
$$

Define $G:\widehat V\to I^{n-2}$ by
$$
G_j=c_L(\Phi_j)\quad(1\le j\le n-k-2),\qquad
G_{n-k-2+i}=c_{1-\eta}(t_i\circ\pi)\quad(1\le i\le k).
$$

Then
$$
\overline{G^{-1}(\Int I^{n-2})}
\subset K=\Phi^{-1}([-L,L]^{n-k-2})\cap(T\circ\pi)^{-1}([-1+\eta,1-\eta]^k).
$$

By properness and the boundary condition on $T$, $K$ is compactly contained in $\Int\widehat V$. Choose $\chi\in C_c^\infty(\Int\widehat V,[0,1])$ equal to $1$ near $K$ and a regular value $a\in(0,1)$. Thus
$$
W=\{\chi\ge a\},\qquad K\subset\Int W,\qquad G(\partial W)\subset\partial I^{n-2}.
$$

We claim that
\begin{equation}\label{eq:lifted-fibre}
(f\circ\pi|_W)_*z(G|_W)=(\deg F)z_M .
\end{equation}

Write $B=(\Theta\circ f,T)$ and $\widehat B=(\Phi,T\circ\pi)$. Choose a product neighborhood $D$ of $0$ with
$$
\overline D\subset(-L,L)^{n-k-2}\times(-1+\eta,1-\eta)^k,\qquad
\pi_{\T}\times\mathrm{id}:D\xrightarrow{\;\cong\;}D'.
$$

Then $\widehat B^{-1}(D)\subset\Int W$, and the pullback construction yields an orientation-preserving diffeomorphism of pairs
$$
\pi:\bigl(\widehat B^{-1}(D),G^{-1}(0)\bigr)\xrightarrow{\;\cong\;}
\bigl(B^{-1}(D'),B^{-1}(\pi_{\T}(0),0)\bigr).
$$

Write $\eta_0,\eta_{(\pi_{\T}(0),0)}$ for the local orientation classes. On $\widehat B^{-1}(D)$, relative to the complement of $G^{-1}(0)$,
$$
G=\left(\frac{\Phi}{L},\frac{T\circ\pi}{1-\eta}\right)
\quad\Longrightarrow\quad
G^*\eta_0=\widehat B^*\eta_0=\pi^*B^*\eta_{(\pi_{\T}(0),0)}.
$$

Excision and naturality of the cap product now yield
$$
(\pi|_W)_*z(G|_W)=[V,\partial V]_{\Z}\frown B^*(\eta_{\T}\times\omega_k).
$$

Let $\operatorname{pr}_M:M\times I^k\to M$ be the projection. Since $B=(\Theta\times\mathrm{id})\circ F$, the projection formula yields
$$
\begin{aligned}
(f\circ\pi|_W)_*z(G|_W)
&=(\operatorname{pr}_M)_*\bigl(F_*[V,\partial V]_{\Z}\frown(\Theta^*\eta_{\T}\times\omega_k)\bigr)\\
&=(\deg F)[M]_{\Z}\frown\Theta^*\eta_{\T}.
\end{aligned}
$$

This proves \cref{eq:lifted-fibre} without any regularity assumption on $T$ beyond continuity.

Here $\deg F=1$. Since continuous maps send spherical classes to spherical classes, some component $W_0$ of $W$ satisfies $z(G|_{W_0})\notin\Sph_2(W_0)$. The map $G|_{W_0}$ is onto. Indeed, if its compact image missed an interior point, the local orientation class there would pull back to zero.

Write $W_j^\pm=W_0\cap G_j^{-1}(\{\pm1\})$ and use the intrinsic metric on $W_0$. For $1\le j\le n-k-2$, every curve from $W_j^-$ to $W_j^+$ changes $\Phi_j$ by at least $2L$, so
$$
\dist_{W_0}(W_j^-,W_j^+)\ge\frac{2L}{C_\Phi}.
$$

For $1\le i\le k$, write $V_i^\pm(\eta)=\{\pm t_i\ge1-\eta\}$. Projection by $\pi$ preserves curve lengths, hence
$$
\dist_{W_0}(W_{n-k-2+i}^-,W_{n-k-2+i}^+)
\ge d_i(\eta)=\dist_g(V_i^-(\eta),V_i^+(\eta)).
$$

As $\eta\to 0$, these compact sets decrease to $V_i^\pm$. Taking a convergent subsequence of minimizing pairs yields $d_i(\eta)\to d_i$. By \cref{thm:spherical-fibres} on $W_0$,
$$
\inf_V R_g\le\inf_{W_0}R_{\pi^*g}\le4\pi^2\frac{n-1}{n}
\left(\sum_{i=1}^k\frac1{d_i(\eta)^2}+\frac{(n-k-2)C_\Phi^2}{4L^2}\right).
$$

Let $L\to\infty$ and then $\eta\to 0$.
\end{proof}

\begin{remark}[Degree and endpoint cases]\label{rem:degree-variants}
The proof only requires $(\deg F)z_M\notin\Sph_2(M)$. It also allows disconnected $V$, using the sum of the component degrees. A component of nonzero degree maps onto $M\times I^k$, so every opposite-face distance is finite.

When $k=n-2$ and $n\ge3$, take $M$ to be a closed oriented surface of positive genus. In this case the projection formula directly yields $f_*z(T)=(\deg F)[M]_{\Z}$. For $\deg F\ne0$, some component has non-spherical fibre class and maps onto the cube. Applying \cref{thm:spherical-fibres} to this component proves \cref{eq:sys-cube}.

For a closed SYS manifold $M^n$, take $V=M$, $f=\mathrm{id}$ and omit the $I^k$ factor. The same construction with the $n-2$ coordinates of $\Phi$ yields $(\pi|_W)_*z(G|_W)=z_M$ and
$$
\inf_M R_g\le4\pi^2\frac{n-1}{n}\frac{(n-2)C_\Phi^2}{4L^2}.
$$

Letting $L\to\infty$ recovers the closed SYS obstruction.
\end{remark}

\subsection{Optimality of the constant}\label{subsec:optimality}

\begin{proof}[Proof of optimality in \cref{thm:sys-cube}]
Fix $M^{n-k}$, $k$ and a Riemannian metric $h$ on $M$. Write $D^k=\{t\in\R^k:\sum\limits_{i=1}^k t_i^2\le1\}$ and $V=M\times D^k$. Following Gromov's band example \cite[pp.~653--654]{Gro18}, define
$$
g_\varepsilon=dt_1^2+\left(\frac{\cos(\varepsilon t_1)}{\cos^2\varepsilon}\right)^{\frac4n}
\left(h+\sum_{j=2}^k dt_j^2\right),\qquad 0<\varepsilon<\frac\pi2.
$$

For $\varepsilon$ sufficiently close to $\frac\pi2$, write
$$
b=(\cos\varepsilon)^{\frac1n},\quad a=\sqrt{1-(k-1)b^2},\qquad
F_\varepsilon(x,t)=(x,c_a(t_1),c_b(t_2),\ldots,c_b(t_k)).
$$

Since $a^2+(k-1)b^2=1$, every point of $\partial D^k$ maps to a cube face. The origin has one positively oriented preimage under the coordinate map, so $\deg F_\varepsilon=1$. The opposite-face distances satisfy
$$
d_1=2a,\qquad d_j\ge 2b(\cos\varepsilon)^{-\frac2n}=2(\cos\varepsilon)^{-\frac1n}
\quad(2\le j\le k).
$$

The first equality is realized on the first coordinate axis. The other bounds follow from the minimum of the warping factor. By the warped product formula,
$$
R_{g_\varepsilon}=\frac{4(n-1)}n\varepsilon^2+
\left(\frac{\cos^2\varepsilon}{\cos(\varepsilon t_1)}\right)^{\frac4n}R_h
\longrightarrow\frac{\pi^2(n-1)}n
$$
uniformly as $\varepsilon\to\frac\pi2$. Since $d_1\to2$ and all remaining widths tend to infinity,
$$
\frac{\displaystyle\inf\limits_V R_{g_\varepsilon}}{\displaystyle\sum\limits_{i=1}^k d_i^{-2}}
\longrightarrow 4\pi^2\frac{n-1}{n}.
$$

For $k=1$ we have $a=1$ and the sum in the metric is empty.
\end{proof}

\section{Applications to SYS bands and SYS-enlargeability}\label{sec:applications}

We use the band terminology of \cite[Sections~5--6]{Gro18} and \cite[Appendix~A]{Jia26}. A compact oriented band has a decomposition $\partial V=\partial_-V\sqcup\partial_+V$ into two nonempty unions of boundary components. Its width is
$$
\width(V,g)=\dist_g(\partial_-V,\partial_+V).
$$

It is an SYS band if it admits a smooth map $F=(f,t):V\to M^{n-1}\times I$ of relative degree one with $M$ closed and SYS and $t|_{\partial_\pm V}=\pm1$. In dimension three we allow a closed oriented surface of positive genus as the target $M$.

\begin{corollary}[SYS band inequality, {\cite[Theorem~A.4]{Jia26}}]\label{cor:sys-width}
Let $n\ge3$. Every compact oriented SYS band $(V^n,g)$ with $R_g\ge\sigma>0$ satisfies the sharp bound
$$
\width(V,g)\le 2\pi\sqrt{\frac{n-1}{n\sigma}} .
$$

\end{corollary}

\begin{proof}
Choose a smooth $\rho:V\to I$ with $\rho^{-1}(\{\pm1\})=\partial_\pm V$. For instance, use signed collar functions decreasing in absolute value from $1$ to $0$ and extend by zero. The straight-line homotopy from $t$ to $\rho$ fixes $\partial V$, so $(f,\rho)$ has relative degree one and $d_1=\width(V,g)$. By \cref{thm:sys-cube,rem:degree-variants},
$$
\sigma\le\inf_V R_g\le4\pi^2\frac{n-1}{n\,\width(V,g)^2}.
$$

The example in \cref{subsec:optimality} with $k=1$ proves sharpness, also for a surface target when $n=3$.
\end{proof}

For a Riemannian manifold $(X^n,g)$, write
$$
\width_{\mathrm{SYS}}(X,g)=\sup_{\iota:V^n\looparrowright X}\width(V,\iota^*g),
$$
where $\iota$ ranges over smooth immersions of compact SYS bands. We call $(X,g)$ \emph{SYS-enlargeable} if this supremum is infinite.

\begin{corollary}[{\cite[Theorem~1.1 and Corollary~A.6]{Jia26}}]\label{cor:sys-enlargeable}
If $(X^n,g)$ is SYS-enlargeable and $n\ge3$, then $\inf\limits_X R_g\le0$. In particular, no closed SYS-enlargeable manifold or closed SYS manifold admits a metric of positive scalar curvature.
  \end{corollary}

\begin{proof}
Every such immersion is a local isometry on the interior for the pullback metric. Thus $R_g\ge\sigma>0$ would bound all the widths by \cref{cor:sys-width}. On a closed manifold any two metrics are uniformly equivalent, so infinite SYS-width is independent of the metric. The closed SYS case also follows directly from \cref{rem:degree-variants}.
\end{proof}

\begin{remark}[Examples]\label{rem:examples}\leavevmode
\begin{enumerate}
\item Let $X$ be Schick's five-manifold \cite[Example~2.2]{Sch98}, with the surgery framing chosen to induce the product framing on one lift of the surgery circle in the threefold torus cover. Then $X$ is SYS but not iso-enlargeable. Its threefold cover admits positive scalar curvature (cf.~\cite{GL80}).
\item A closed oriented hyperbolic three-manifold $N$ with $b_1(N)=0$ is both iso-enlargeable and SYS-enlargeable but not SYS (cf.~\cite[Section~4]{Gro18}).
\item\label{item:circle-bundle} Let $\pi:E^5\to\T^4$ be the principal circle bundle with Euler class
$$
e(E)=x_1\smile x_2+x_3\smile x_4,
$$
where $x_i$ are the coordinate one-classes. Then $E$ is SYS-enlargeable but not SYS (cf.~\cite[Section~4]{He26}).
\item The product $X\times N$ is SYS-enlargeable but neither SYS nor iso-enlargeable (cf.~\cite[Section~6]{Gro18}).
\end{enumerate}
\end{remark}

\section*{Acknowledgments}
The author would like to express his sincere gratitude to his advisor, Professor Yuguang Shi, for his generous guidance, encouragement, and support throughout this work. The author also thanks Shihang He for pointing out the circle bundle example in \cref{rem:examples}(\ref{item:circle-bundle}).

\section*{AI use announcement}
GPT-6.2 Sol assisted with drafting and polishing the manuscript. The author also used AI to work out some technical details of the analysis.

\bibliographystyle{amsalpha-nodash}
\bibliography{reference}
\end{document}